\documentclass[12pt,a4paper]{article}
\usepackage[a4paper,margin=22mm]{geometry}
\usepackage{amsmath,amssymb,amsthm,graphicx,booktabs,array,tabularx,microtype,ragged2e}
\usepackage{float,placeins}
\usepackage[colorlinks=true,linkcolor=black,citecolor=black,urlcolor=blue]{hyperref}
\hypersetup{pdftitle={Global statistical resolution of positive kinetic mixtures under correlated measurements},pdfauthor={Kaizhe Zhang and Mingkang Zhao}}
\makeatletter\g@addto@macro\UrlBreaks{\do\.}\makeatother
\newtheorem{theorem}{Theorem}
\newtheorem{corollary}[theorem]{Corollary}
\title{Global statistical resolution of positive kinetic mixtures under correlated measurements}
\author{Kaizhe Zhang$^1$ and Mingkang Zhao$^2$\\[4pt]
\small $^1$School of Energy and Environment, City University of Hong Kong, Hong Kong SAR, China\\
\small $^2$School of Physics and Astronomy, Sun Yat-sen University, China\\[4pt]
\small K. Zhang: \href{mailto:kaizzhang9-c@my.cityu.edu.hk}{\nolinkurl{kaizzhang9-c@my.cityu.edu.hk}}\quad \href{https://orcid.org/0009-0007-5676-122X}{ORCID 0009-0007-5676-122X}\\
\small M. Zhao: \href{mailto:zhaomk5@mail3.sysu.edu.cn}{\nolinkurl{zhaomk5@mail3.sysu.edu.cn}}\quad \href{https://orcid.org/0009-0003-4485-8092}{ORCID 0009-0003-4485-8092}}
\date{}
\begin{document}
\maketitle
\begin{abstract}
We ask how many repeated decay measurements distinguish a known positive rate mixture from alternatives that place a specified minimum mass at a nearby rate. For independent Gaussian measurement vectors with a fixed known reference mean and a common known covariance, the distance to the set of alternative means gives the exact replication budget at specified error probabilities. We obtain its sharp collision asymptotic uniformly over relative rate spacings and positive weights, including arbitrarily uneven collisions and vanishing weights. A small mass at a remote rate can lower the leading separation. Cap the condition number of the covariance whitened by a positive diagonal baseline at $K$. For any finite exponential grid of at least twice as many distinct positive sampling times as reference rates, the exact worst-case leading budget inflation over this covariance class is determined by the smaller of two endpoint cosines. It is at most $(K+1)^2/(4K)$ and can diverge without a condition-number cap even at fixed marginal variances. The collision law extends to smooth kernels with a global positive witness in any fixed data norm. For Stieltjes readings we give an exact finite-error mass bound when the extremal nodes lie in the physical rate range.
\end{abstract}
\noindent\textbf{Keywords.} kinetic inverse problems, positive mixtures, statistical resolution, correlated noise, optimal experimental design
\justifying
\setlength{\parindent}{1em}
\setlength{\abovedisplayskip}{8pt plus 2pt minus 2pt}
\setlength{\belowdisplayskip}{8pt plus 2pt minus 2pt}
\section{What three decay readings can distinguish}
Suppose the mean readings of a single-rate reference are known at three times. A second sample gives half its signal at a nearby rate. Where can the other half lie so that the readings are as close as possible? With one covariance studied here, a small nondecaying component conceals more of the change than local splitting alone. Its mass tends to zero as the rates approach one another, yet a local design underestimates the leading replication budget by a factor of five.

Let $\mu$ be the fraction of the initial signal carried by each range of rates. At the sampling times $t_1,\ldots,t_n$, an experiment measures a noisy version of the mean vector
\begin{equation}\label{eq:kinetic-readings}
 m(\mu)=\int_{[0,\infty)}(e^{-t_1k},\ldots,e^{-t_nk})^\top\,d\mu(k).
\end{equation}
For separate error bands on the coordinates of \eqref{eq:kinetic-readings}, earlier work gives the largest mass possible at the query, uniformly over shrinking gaps and weights \cite[Theorem~2]{baseline}. Here the required mass is fixed. We minimize the distance between the two mean vectors in units of their joint noise. A distant component may then change which alternative is hardest to distinguish.

The Taylor expansion about the cluster centre gives a local distance after the lower-order terms cancel. Small masses at other rates generate a closed cone of changes to the measured vector. The distance from the negative of the surviving Taylor term to this cone gives the sharp coefficient. Theorem~\ref{thm:main} bounds the error uniformly even when a reference weight tends to zero or one gap closes much faster than another. With a known Gaussian covariance the separation fixes the number of independent repetitions needed at specified error probabilities.

This formulation connects two strands of inverse-problem theory. Statistical moduli relate an observation distance to the difficulty of an inference problem \cite{donoho,donliu}, and projection separates Gaussian hypotheses with convex sets of means \cite{gjn}. Local mixture geometry describes the directions contributed by nearby and off-support components \cite{gassiat}. Le and coauthors study tangent directions for maximum-likelihood estimation with a fixed component budget \cite{le}. Denoyelle, Duval and Peyr\'e transfer a nondegenerate limiting certificate to finite positive clusters in a penalized support-recovery problem \cite[Theorems~1 and 2]{support}. Related sign tests and algorithms appear in \cite{duval,denoyelle}. Liu and Ammari derive minimax rates for individual locations and amplitudes from band-limited Fourier data, with cluster geometry and amplitude bounds fixed \cite[Theorem~2.3]{liuammari}. Moment extremality and rational quadrature also supply the finite-support constructions used below \cite{krein,gautschi}. In our problem the target is the fraction at one specified rate, and every positive mixture satisfying that requirement competes with the reference. A bound on all competitors and a distribution that achieves the same leading separation are both needed.

Sections~\ref{sec:core}--\ref{sec:budget} construct such competitors and express the largest replication penalty in terms of an angle. On an irregular exponential grid one finds that angle by evaluating the response at zero rate and in the limit of arbitrarily fast decay. Theorem~\ref{thm:fixed} shows why the full covariance matters even if each instrument channel has the same variance. We then identify which parts of the argument depend on the exponential response, and which extend to other instruments. The \href{https://arxiv.org/abs/2612.04465v2}{mathematical supplement} gives the finite-displacement calculation for three readings, the verification details and further design examples. See \texttt{Mathematical\_Supplement.pdf} under Ancillary files on the arXiv abstract page.

\section{The cost of placing mass at a nearby rate}\label{sec:core}
For the readings \eqref{eq:kinetic-readings}, fix $r\ge1$, $n\ge M=2r$,
distinct positive sampling times, an interior rate $k_*>0$ and a positive
definite covariance $\Sigma$. Extend $f(k)=(e^{-t_i k})_{i=1}^n$ to
$K=[0,\infty]$ by $f(\infty)=0$. In noise units the response at displacement
$x\in I=[-k_*,\infty]$ is $A(x)=\Sigma^{-1/2}f(k_*+x)$.
Write $B_j=A^{(j)}(0)/j!$, $V=\operatorname{span}(B_1,\ldots,B_{M-1})$,
and let $\Pi$ denote orthogonal projection onto $V^\perp$.
Let $x_1,\ldots,x_r$ be distinct reference offsets and $w_1,\ldots,w_r$ their positive weights, summing to one. Thus $L_0p=\sum_i w_i p(x_i)$ is the reference average of $p$. Put $z=q-k_*$, distinct from every $x_i$, and let $H=\max(|z|,\max_i|x_i|)$ measure the cluster radius. The polynomial $P(X)=\prod_i(X-x_i)$ vanishes at the reference sites. The cardinal polynomials $\ell_i$ of degree $r-1$ take value one at $x_i$ and zero at the other sites. These polynomials give the following three quantities.
\begin{equation}\label{eq:collision-scale}
 \omega=(\sum_i\ell_i(z)^2/w_i)^{-1},\qquad d=P(z)\sqrt{\omega},
 \qquad \beta=\lambda/(1-\lambda).
\end{equation}
We require at least $\lambda\omega$ of the competing signal at the query.
Let $D_\Sigma(a,q)$ be the infimum of $\|\int A\,d\mu-L_0A\|_2$ over probability
laws on the finite physical displacement axis with $\mu\{z\}\ge a$.
After projecting off the lower moments, the leading Taylor term and the positive
corrections obtained by relocating mass from the centre are
\begin{equation}\label{eq:remote-cone}
 v=\Pi B_M,\qquad s(x)=\Pi(A(x)-A(0)),\qquad
 T=\overline{\operatorname{cone}}\{s(x):x\in I\},
\end{equation}
where $\operatorname{cone}$ denotes finite positive sums. The distance and its dual contrast are
\begin{align}
 \gamma&=\operatorname{dist}(-v,T)\notag\\
 &=\max\{b^\top B_M:b\perp V,\ \|b\|_2\le1,\
                 b^\top(A(x)-A(0))\ge0\quad(x\in I)\}.\label{eq:cone}
\end{align}
\begin{theorem}\label{thm:main}
For $\lambda$ in any fixed compact subinterval of $(0,1)$, uniformly in all distinct sites and all positive normalized weights,
\begin{equation}\label{eq:collision-distance}
 D_\Sigma(\lambda\omega,k_*+z)=d^2\beta\, [\gamma+O(H)].
\end{equation}
Here $\gamma>0$ depends only on the fixed design, covariance and centre.
The upper estimate uses a probability measure on finite physical rates. One may use the query, $r$ other local sites and at most $n-M$ additional sites. The unconstrained jet constant $\|v\|$ is sharp exactly when $v^\top s(x)\ge0$ on $I$.
\end{theorem}

\begin{proof}[Proof of Theorem~\ref{thm:main}]
\emph{1. Why the scale is $\beta d^2$.}
For a polynomial $p$ of degree $<r$, evaluation at the query costs
\[
 \omega=\min_{p(z)=1}L_0p^2 .
\]
Indeed, $p(z)=\sum_i\ell_i(z)p(x_i)$, so weighted Cauchy--Schwarz gives
the lower bound, with equality for $p(x_i)=\omega\ell_i(z)/w_i$.
Reserving $\lambda\omega$ at $z$ therefore uses the fraction $\lambda$
of the smallest available quadratic budget.
The monic polynomial of least degree that vanishes on the reference support is $P$.
If all moments below degree $M=2r$ agree with the reference, a monic
square of degree $M$ measures exactly the discrepancy in the $M$th moment.
Lemma~\ref{lem:local-completion} constructs such a square $Q^2$ with
$\lambda\omega Q(z)^2-L_0Q^2=\beta d^2$ and a positive law attaining this
value; see \eqref{eq:kernel-energy}. Put $\delta=\beta d^2$.
We next determine what part of a change of size $\delta$ survives in the
actual readings when all other rates are available.

\emph{2. The surviving vector and the global supporting contrast.}
Changing the lower moments at order $\delta$ adds vectors in $V$ to $B_M$.
A positive mass $\delta c$ moved from the centre to $y$ adds
$\delta c(A(y)-A(0))$. Projection gives the local vector $v$ and the
cone $T$ in \eqref{eq:remote-cone}.
To see that this cone has a compact base, take the constant and $M$ raw
exponentials. Their jet matrix at the centre is a scaled Vandermonde
matrix. Choose their combination $h_0$ with leading term $x^M$ and all
lower coefficients zero. Division by an exponential and repeated use of
Rolle's theorem bound the number of real zeros by $M$, counting
multiplicity. Thus $h_0>0$ at every other finite site since $M$ is even.
Its constant coefficient is nonzero, as $M$ exponentials alone allow
only $M-1$ zeros. Hence $h_0(\infty)>0$. In whitened coordinates
$h_0=b_0^\top(A-A(0))$ with $b_0\perp V$ and $b_0^\top v=1$.
The normalized rays $s(x)/h_0(x)$ extend to $v$ at zero. Their compact
convex hull lies in $b_0^\top u=1$ and generates $T$. In particular
$\|v+t\|\ge1/\|b_0\|$ for $t\in T$.

Let $t^\circ$ be the projection of $-v$ onto $T$. The unit residual
$b=(v+t^\circ)/\gamma$ satisfies $b^\top T\ge0$,
$b^\top t^\circ=0$ and $b^\top v=\gamma$. These identities give
\eqref{eq:cone} by Cauchy--Schwarz. They also show that $t^\circ=0$
exactly when $v^\top s(x)\ge0$ for every $x$. In the exposed face
$b^\perp\cap T$, the centre ray is excluded by $b^\top v>0$.
Conical Carath\'eodory in $V^\perp\cap b^\perp$ represents $t^\circ$
by at most $n-M$ noncentral rays. For their coefficients $c_l>0$ and
sites $y_l$, lift the projected equality back to the readings:
\begin{equation}\label{eq:optimal-lift}
 B_M+\sum_{j=1}^{M-1}u_j B_j+\sum_l c_l(A(y_l)-A(0))=\gamma b .
\end{equation}
The coefficients $u_j,c_l$ and sites $y_l$ depend only on the fixed
instrument and centre. An empty sum covers $t^\circ=0$.

\emph{3. A positive spectrum attains the upper estimate.}
Reserve $\tau=\delta\sum_l c_l$ for the remote sites. Apply
Lemma~\ref{lem:local-completion} with query mass
$a'=\lambda\omega/(1-\tau)$ and the lower-moment shifts in
\eqref{eq:optimal-lift}. In the normalized cardinal basis the residual
Gram block is uniformly positive. Setting its Schur complement to zero
gives a rank-$r$ positive moment matrix. Its spectral quadrature gives
$r$ distinct companions with positive weights at offsets $O(H)$.
Thus $(1-\tau)\nu+\delta\sum_l c_l\delta_{y_l}$ is a probability
with exactly $\lambda\omega$ at the query for small $H$.
The centre is interior, so the companions are physical. A site at infinity
may be replaced by a finite one with $\|A(y_l)-A(\infty)\|\le H$,
changing the readings by $O(\delta H)$.
Now $L_0A=A(0)+O(H)$ and $\tau=O(H^M)$.
By \eqref{eq:local-response} the mean difference of this law is
$\delta(\gamma b+O(H))$. The interpolation estimate applies to the
exponential channels with $\Omega(CH)=O(H)$.

\emph{4. A global certificate gives the matching lower estimate.}
Use the unperturbed $Q$ of \eqref{eq:kernel-energy}. With
$g=b^\top(A-A(0))$, Lemma~\ref{lem:hermite-response} interpolates
at the doubled roots of $Q$ and repairs the contrast away from the cluster
with a multiple of the strict witness $h_0$. The resulting $\psi$ is
nonnegative on the full axis, has coefficient vector $b+O(H)$ and equals
$Q^2(\gamma+O(H))$ on the cluster. Every competing probability $\mu$
places at least $\lambda\omega$ at $z$. Hence
\begin{equation}\label{eq:certificate-bound}
 (1+O(H))\|\textstyle\int A\,d\mu-L_0 A\|
 \ge\lambda\omega\psi(z)-L_0\psi
 \ge\gamma\delta-O(H)(\lambda\omega Q(z)^2+L_0 Q^2).
\end{equation}
The parenthesis equals $(1+2\beta)\delta$ by \eqref{eq:kernel-energy}.
The normalized moment bounds and the Hermite estimates in the two
lemmas are uniform in all relative gaps and all positive weights.
Since $\beta$ stays bounded on the stated range of $\lambda$, this
lower estimate and the physical upper estimate give \eqref{eq:collision-distance}.
\end{proof}

The following two lemmas supply the moment and interpolation estimates used above.
They adapt the normalized cardinal basis and double-node interpolation of \cite[Appendix~B.2]{baseline} and the prescribed-node quadrature of \cite[Lemma~1]{baseline}.

\newtheorem{collisionlemma}{Lemma}
\renewcommand{\thecollisionlemma}{\Alph{collisionlemma}}
\begin{collisionlemma}[Local moment completion]\label{lem:local-completion}
Fix real $u_1,\ldots,u_{M-1}$ and $c\ge0$. With $\delta=\beta d^2$
from \eqref{eq:collision-scale}, set $\tau=c\delta$ and $a'=\lambda\omega/(1-\tau)$.
For small $H$ there is a probability $\nu$ on $z$ and $r$ distinct companion
offsets in $[-C H,C H]$, with mass $a'$ at $z$, such that
\begin{equation}\label{eq:local-moment-completion}
 \int X^j\,d\nu-L_0 X^j =
 \begin{cases}\delta u_j,&1\le j<M,\\ \delta(1+O(H)),&j=M.\end{cases}
\end{equation}
The bounds are uniform in the relative spacings and weights.
\end{collisionlemma}
\begin{proof}
Write $\lambda'=a'/\omega$. By Cauchy--Schwarz, $\omega\le1$; hence
$\tau=O(H^M)$ and $\lambda'$ remains in a compact subset of $(0,1)$.
Specify $L1=1$ and $LX^j=L_0X^j+\delta u_j$ for $1\le j\le M$, leaving $u_M$ free.
The residual $L'=L-a'\mathrm{ev}_z$ has Gram matrix
$\left(\begin{smallmatrix}U&m\\m^\top&l\end{smallmatrix}\right)$ in the basis
$(\ell_i/\sqrt{w_i})_{i=1}^r,P/d$. With $e_i=\sqrt{\omega}\ell_i(z)/\sqrt{w_i}$ and $\|e\|=1$,
\begin{equation}\label{eq:residual-gram}
 U=I-\lambda'ee^\top+O(H^2),\qquad m=-\lambda'e+O(H),\qquad
 l=\beta u_M-\lambda'+O(H).
\end{equation}
Indeed $d\ell_i/\sqrt{w_i}=(z-x_i)e_i\prod_{j\ne i}(X-x_j)$.
Its coefficients are $O(H)$ and $P=X^r+\sum_{j<r}O(H)X^j$.
In the products of these rescaled polynomials the moment perturbation
acts with factor $\delta/d^2=\beta$. Only $P^2$ sees $u_M$, with coefficient one.
Thus \eqref{eq:residual-gram} holds without an inverse gap or weight.
Since $U$ is uniformly positive definite, setting $l=m^\top U^{-1}m$
gives $\beta u_M=\lambda'/(1-\lambda')+O(H)$, hence $u_M=1+O(H)$.
The completed matrix is positive semidefinite of rank $r$ with monic kernel polynomial
\begin{equation}\label{eq:kernel-polynomial}
 Q=P-d\sum_i (U^{-1}m)_i\ell_i/\sqrt{w_i},\qquad
 Q(z)/P(z)=1-e^\top U^{-1}m=(1-\lambda')^{-1}+O(H).
\end{equation}
Rescaling $X=Ht$ in \eqref{eq:kernel-polynomial} gives a monic polynomial
$H^{-r}Q(Ht)$ with bounded coefficients, so its roots lie in $|X|\le CH$.

For the finite atomic representation (cf.\ \cite{curtofialkow,golubwelsch}),
multiply by $X$ modulo $Q$ in the space of polynomials of degree $<r$
with inner product $L'(pq)$. The kernel relation $L'(Qp)=0$ for $\deg p\le r$
makes this operator self-adjoint. The vector $1$ is cyclic, so its spectral
measure has $r$ simple real sites, the roots of $Q$, with strictly positive
weights. Division by $Q$ reproduces all moments through degree $2r$
because the quotient has degree at most $r$. Adding $a'\delta_z$ gives
\eqref{eq:local-moment-completion}, with $Q(z)\ne0$ by \eqref{eq:kernel-polynomial}.

For $c=0$ and $u_1=\cdots=u_{M-1}=0$ the blocks in \eqref{eq:residual-gram}
are exact and $u_M=1$. Formula \eqref{eq:kernel-polynomial} becomes
$Q=P+\beta d\sum_i e_i\ell_i/\sqrt{w_i}$, giving
\begin{equation}\label{eq:kernel-energy}
 Q(z)=P(z)/(1-\lambda),\qquad L_0 Q^2=\beta^2d^2,\qquad
 \lambda\omega Q(z)^2-L_0 Q^2=\delta .
\end{equation}
\end{proof}

\begin{collisionlemma}[Hermite estimates for a physical response]\label{lem:hermite-response}
Let $F(x)$ be a continuous channel vector on a compactified rate interval with
a physical neighbourhood of $0$, and $C^M$ there. Write $F_j=F^{(j)}(0)/j!$,
let $\Omega$ bound the local oscillation of $F^{(M)}$, and put $E_H=H+\Omega(CH)$
for a sufficiently large fixed $C$. The probability in \eqref{eq:local-moment-completion} satisfies
\begin{equation}\label{eq:local-response}
 \int F\,d\nu-L_0F=\delta\bigl(F_M+\textstyle\sum_{j=1}^{M-1}u_j F_j+O(E_H)\bigr).
\end{equation}
Suppose in addition the jets $F_1,\ldots,F_M$ are independent and the measured potentials
$g=b^\top(F-F(0))$ and $h$ vanish through order $M-1$ at $0$. Suppose $g\ge0$ globally
with top coefficient $\gamma>0$, and $h>0$ off $0$ with positive top coefficient.
For $Q$ in \eqref{eq:kernel-energy} there exists a constant plus a channel combination $\psi$ with
\begin{equation}\label{eq:global-certificate}
 \psi\ge0,\qquad b_\psi=b+O(H),\qquad
 \psi(x)=Q(x)^2[\gamma+O(E_H)]\quad (|x|\le H),
\end{equation}
where $b_\psi$ is the nonconstant coefficient vector.
\end{collisionlemma}
\begin{proof}
On the doubled reference list the Hermite interpolant to $F$ has monomial
coefficients $F_j+O(H)$ for $j<M$. Indeed the Newton coefficients are
simplex averages of derivatives divided by the corresponding factorial,
and conversion from Newton to monomial coefficients changes each by $O(H)$.
On $|x|\le CH$ the interpolation remainder is
$P(x)^2[F_M+O(\Omega(CH))]$ by the same divided-difference formula
\cite[eq.~(52)]{deboor}. As $P^2$ is monic and its lower coefficients are
$O(H)$, \eqref{eq:local-moment-completion} gives $\int P^2\,d\nu=\delta(1+O(H))$,
whereas $L_0P^2=0$. Integrating the interpolant and its remainder proves \eqref{eq:local-response}.

Choose $M$ channel rows with nonsingular jet minor and include the constant.
In this subspace perturb each of $g,h$ to have double zeros at the roots
of $Q$ while keeping its top coefficient at $0$. Use Newton divided differences
of orders $0,\ldots,M-1$ on the doubled roots as the first $M$ equations.
Their matrix differs by $O(H)$ from the centre jet matrix, and the unchanged
last row fixes order $M$. The right sides for the perturbations are $O(H)$
since the lower jets vanish. The inverse stays bounded, so the coefficient
changes are $O(H)$. Call the resulting potentials $g_H,h_H$.
Their top derivatives are positive on a fixed neighbourhood of $0$ for all
small $H$. The Hermite remainder there is $Q^2$ times a positive divided
difference. On the compact complement $g_H\ge-C_1H$ and $h_H\ge c_1>0$.
Thus $\psi=g_H+C_2Hh_H$ is globally nonnegative for fixed $C_2>C_1/c_1$.
Applying the remainder formula on the cluster gives \eqref{eq:global-certificate}.
\end{proof}

For one reference site at the centre and a required fraction $1/2$,
\eqref{eq:collision-scale} gives $\omega=1$, $d^2=z^2$ and $\beta=1$.
Halving a small displacement divides the leading distance by four and
multiplies the leading Gaussian replication budget by sixteen.

The closure in \eqref{eq:remote-cone} can add a ray. With four consecutive
times, one reference and $y=e^{-k}-e^{-k_*}$, centred powers give quotient
coordinates $(y^2,y^3,y^4)$. The normalized centre ray is $(1,0,0)$,
whereas every nonzero positive sum of off-centre rays has positive last coordinate.

\section{Which remote rates change the separation distance?}\label{sec:remotecontacts}
One more reading than the minimum gives a particularly simple calculation. After the lower Taylor terms have been removed, a remote component can improve the fit only in a direction on which the optimal contrast vanishes. We call such a site a \emph{contact}. An interior zero of a nonnegative contrast costs at least two orders of vanishing; an endpoint zero costs one.
\begin{corollary}[One surplus reading]\label{cor:one}
If $n=M+1$, write $u_-=s(-k_*)$, $u_+=s(\infty)$ and $a_+=\max(a,0)$ for a scalar $a$. Then
\begin{equation}\label{eq:contact-distance}
 \gamma^2=\|v\|^2-\max_{u\in\{u_-,u_+\}}
                 \frac{(-v^\top u)_+^2}{\|u\|^2}.
\end{equation}
For arbitrary $n\ge M$ an optimal leading correction uses at most $n-M$ remote rays. If its exposing certificate has $I_0$ distinct remote interior contacts and $E$ remote endpoint contacts, then $2I_0+E\le n-M$.
\end{corollary}

\begin{proof}
Use the exposing functional from \eqref{eq:cone}.
The exposing exponential polynomial $g=b^\top(A-A(0))$ has an exact zero of even order $M$ at the centre, since $b^\top v=\gamma>0$. Every other finite interior contact is at least double by positivity. Each finite boundary contact costs at least one zero. A contact at infinity means that the constant exponential coefficient vanishes, reducing the available number of finite zeros from $n$ to $n-1$ by Rolle's theorem. Together these counts give the inequality in the corollary.

All remote rays of the optimal correction lie in this zero set. The limiting ray at the centre has positive pairing with $b$. Both endpoint projections are nonzero by the positive witness $h_0$. For $n=M+1$ the minimizer thus lies on one of two rays, including their common vertex. Minimizing $\|v+cu\|^2$ over $c\ge0$ gives $c=(-v^\top u)_+/\|u\|^2$. Comparing the two endpoint gains gives \eqref{eq:contact-distance}; the common vertex corresponds to using neither.
\end{proof}

For larger grids, a sign test can establish that the local Taylor calculation already gives the global answer. Let $B$ be the \emph{unwhitened} $n$ by $M$ matrix of Taylor vectors through degree $M$ (columns start at degree one), and let $W=\Sigma^{-1}$. Among linear contrasts that cancel the first $M-1$ Taylor terms and give coefficient one on the last, the minimum-variance contrast is $c=WB(B^\top WB)^{-1}e_M$. For an $M$-subset $J$ let $c^J$ extend $B_J^{-\top}e_M$ by zeros. Cramer's rule for the last coefficient of weighted least squares, followed by Cauchy--Binet in its numerator, gives
\begin{equation}\label{eq:subgrid-contrast}
 c=\sum_{|J|=M}\alpha_Jc^J,\qquad
 \alpha_J=\frac{\det B_J\det(WB)_J}{\det(B^\top WB)},\qquad
 \sum_J\alpha_J=1 .
\end{equation}
Each subgrid certificate has the sign of the positive witness $h_0$. If all coefficients in \eqref{eq:subgrid-contrast} are nonnegative, the unconstrained normal is globally admissible and $\gamma=\|v\|$. This holds for independent channels since the numerator becomes $(\det B_J)^2\prod_{j\in J}W_{jj}$. It also holds if all order-$M$ minors of $W$ are nonnegative in increasing time order, by another Cauchy--Binet expansion and the common Vandermonde sign of $\det B_J$. For a general correlated design one may check the sign directly on the full axis using \eqref{eq:cone}.

\paragraph{Realizing specified contact sites.}
Suppose the sampling times are fixed and the noise covariance may vary. Which collections of contact sites can then occur? Every collection allowed by the zero count in Corollary~\ref{cor:one} can be realized with prescribed positive coefficients. Choose any $i$ distinct finite sites in the open physical interval away from $k_*$, any $e$ of the two endpoints, and any strictly positive coefficients $a_y$ at the chosen sites. If $2i+e\le n-M$, some fixed positive definite covariance realizes precisely these sites and coefficients in the optimal leading correction. The coefficients refer to the raw differences $f(y)-f(k_*)$, in units of $\delta$.

First build a contrast with exactly those zeros. Put $d_0=M+2i+e$ and select $d_0$ distinct measured channels. In their span with the constant choose a nonzero function $g$ vanishing to order $M$ at $k_*$, twice at each specified interior site, and at the specified endpoints. The condition at infinity sets the constant coefficient to zero. These are $d_0$ homogeneous linear conditions on $d_0+1$ coefficients. The finite zero count, after removing the constant when required, forces exactly the prescribed orders, no other finite zeros, and a nonzero value at infinity if infinity was omitted. The order-$M$ Taylor coefficient is thus nonzero. Normalize it to one. Then $g\ge0$ everywhere because the imposed interior orders are even. 

Now choose a covariance that makes this contrast optimal. Write $g(k)=b^\top(f(k)-f(k_*))$. Write $B^{\rm raw}_j=f^{(j)}(k_*)/j!$. Set
\begin{equation}\label{eq:contact-precision}
 R=B_M^{\rm raw}+\sum_y a_y(f(y)-f(k_*)),\quad
 W=bb^\top+I-\frac{RR^\top}{R^\top R}.
\end{equation}
Since $b^\top R=1$, \eqref{eq:contact-precision} gives $WR=b$ and $W\succ0$ (the projector vanishes only on the line of $R$). The raw residual $R$ minimizes the $W$-norm over all lower-jet adjustments and positive remote corrections. To see this, observe that every competitor $R'$ pairs with $b$ to at least one, whereas $\|R\|_W=\|b\|_{W^{-1}}=1$. Equality forces $R'=R$ by strict convexity and any remote correction must be supported on the displayed zeros. The limiting ray at the collision point has positive pairing and so carries zero weight in the correction.

It remains to recover the individual coefficients from the minimizing vector. Let $s=i+e$. Evaluations through order $M-1$ at $k_*$ together with evaluations at the $s$ distinct remote sites are independent on the span of the constant and $M+s-1$ measured exponentials. The square homogeneous interpolation problem would otherwise have a nonzero member with at least $M+s$ zeros, counting infinity as before. Eliminating the centre value and the constant gives independence of the raw vectors $B_1^{\rm raw},\ldots,B_{M-1}^{\rm raw}$ and the $s$ remote differences. Thus the prescribed representation of the minimizing vector is unique. The required covariance is $\Sigma=W^{-1}$. This proves that interior remote sites first become possible with two surplus readings, for any time grid. These are the contacts of the leading cone minimizer. Theorem~\ref{thm:main} constructs finite-rate distributions approaching its predicted distance.

\paragraph{From separation distance to hidden mass.}
When $n=M$, the contact count forces the remote correction to vanish. The local derivatives alone then give the separation constant. For the raw square jet matrix $B$,
$\gamma=1/\|B^{-\top}e_M\|_\Sigma$. Writing $t_0=0$, the $i$th entry of $B^{-\top}e_M$ is
\[
 \frac{M!e^{t_i k_*}}{t_i\prod_{j\ne i,\ 1\le j\le M}(t_i-t_j)} .
\]
This is the leading-coefficient formula for polynomial interpolation, with sign $(-1)^M=1$. 

The same distance formula answers the converse experimental question. Given a tolerance on the mean readings, how much mass could a mixture place at the query? For any $n$, let $A_\eta$ be the largest allowed query mass in the closed, reference-centred Mahalanobis ball of radius $\eta$. Monotonicity of the alternative sets gives
$A_\eta=\sup\{a:D_\Sigma(a,q)\le\eta\}$ on the compactification. Uniformly for $\eta/(\gamma d^2)=\xi$ in a compact subinterval of $(0,\infty)$,
\begin{equation}\label{eq:mass-envelope}
 A_\eta/\omega=\xi/(1+\xi)+O(H).
\end{equation}
At a tolerance comparable to $\gamma d^2$, the dimensionless quantity $\xi$ controls the fraction of $\omega$ that fits inside the ball. To obtain the error bound, apply \eqref{eq:collision-distance} at query fractions that bracket $\xi/(1+\xi)$ by $K H$ on either side. The derivative of $\lambda/(1-\lambda)$ is bounded below on a common compact neighborhood. Take $K$ larger than the uniform error constant. The physical construction for \eqref{eq:collision-distance} attains the lower bracket in \eqref{eq:mass-envelope}.

\paragraph{A three-reading experiment in which a slow component matters.}
Take $r=1$, $k_*=\log 2$ and times $(1,2,3)$. In the survival displacement $y=e^{-k}-1/2\in[-1/2,1/2]$, choose a positive definite covariance for which the transformed mean difference is the expectation of
\begin{equation}\label{eq:shear-readings}
 T_c(y)=(y,\,y^2-cy^3,\,y^3).
\end{equation}
Writing \eqref{eq:shear-readings} in terms of the centred readings gives an invertible matrix $W_c$ with rows $(1,0,0)$, $(-1-3c/4,1+3c/2,-c)$, $(3/4,-3/2,1)$, and $\Sigma^{-1}=W_c^\top W_c$. After removing the linear response to a small displacement, the leading quadratic term in survival units is $(1,0)$ in the last two coordinates. A nonzero remote site generates a positive multiple of $(1-cy,y)$. Applying Corollary~\ref{cor:one} at $y=\pm1/2$ yields
\begin{equation}\label{eq:shear-coefficient}
 \gamma_{\rm survival}(c)=[1+(|c|-2)_+^2]^{-1/2}.
\end{equation}
At $c=4$, \eqref{eq:shear-coefficient} gives $\gamma=1/\sqrt5$ in survival units and $1/(4\sqrt5)$ in physical rate units. One can realize this improvement with three physical rates. Write $h$ for the query survival displacement, $\beta=\lambda/(1-\lambda)$. Put $\lambda$ at $h$, $p=16\beta h^2/5$ at $1/2$, and the remaining mass at $-(\lambda h+p/2)/(1-\lambda-p)$. For example, at $\lambda=1/2$ and $h=0.01$ this construction puts just $0.032\%$ of the signal at zero rate. The first moment is zero. In the last two coordinates the mean difference divided by $\beta h^2$ tends to $(1/5,2/5)$. This vector has length $1/\sqrt5$. The endpoint here represents a nondecaying component. For negative shear of the same magnitude the remote endpoint instead has infinite rate; arbitrarily large finite rates achieve the same leading correction.
\begin{figure}[ht]
\centering\includegraphics[width=.99\linewidth]{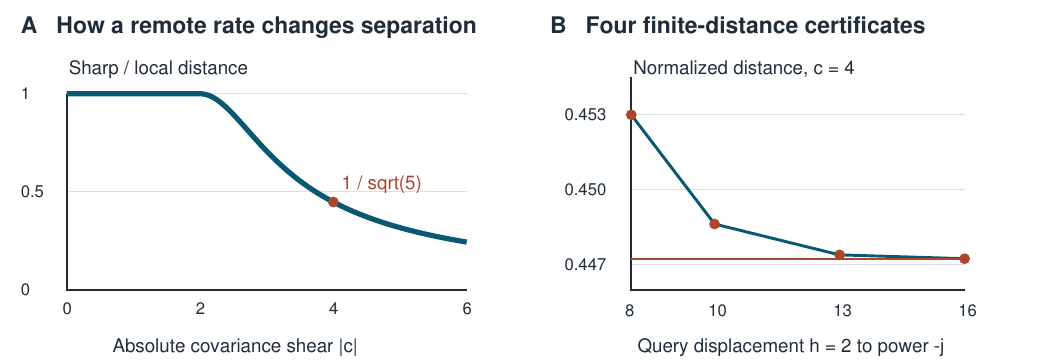}
\caption{When can an extra, distant rate conceal a nearby component? Left, for every fixed query fraction strictly between zero and one, the leading separation first falls below its local prediction as $|c|$ increases past $2$. Right, at $c=4$ and $\lambda=1/2$ the red points show finite distances divided by $\lambda h^2/(1-\lambda)$. Each is enclosed in a rational interval of width at most $10^{-18}$. The horizontal line is the limiting value $1/\sqrt5$.}\label{fig:transition}
\end{figure}

\section{How does channel covariance change the required replication?}\label{sec:budget}
Fix a known reference mean and two target error probabilities whose sum is less than one. As the separation tends to zero, the Gaussian budget grows as its inverse square with relative rounding error $o(1)$. The ratio of the global budget to its local-derivative prediction thus tends to $\mathcal B=(\gamma_{\rm loc}/\gamma_{\rm glob})^2$.

Whiten first by a fixed positive diagonal reference covariance $S_0$. Put $B_j^0=S_0^{-1/2}f^{(j)}(k_*)/j!$, $L=\operatorname{span}(B^0_1,\ldots,B^0_{M-1})$, $U=L^\perp$, and $v_0=P_U B_M^0$. Let $T_0$ be the closed cone generated by the projected differences $P_U S_0^{-1/2}(f(k)-f(k_*))$. For actual covariance $\Sigma\succ0$, the precision in these coordinates is $W=S_0^{1/2}\Sigma^{-1}S_0^{1/2}$. Completing the square in the discarded directions and inverting the block matrix give, for $u\in U$,
\begin{equation}\label{eq:quotient-precision}
 \min_{w\in L}\|u+w\|_W^2=u^\top G u,\qquad
 G=W_{UU}-W_{UL}W_{LL}^{-1}W_{LU}=[(W^{-1})_{UU}]^{-1}.
\end{equation}
The spectrum of $G$ lies between the extreme eigenvalues of $W$, by the minimum in \eqref{eq:quotient-precision} and the choice $w=0$. Conversely, scaling a quotient metric to have spectrum in $[1,K]$ and extending it by the identity on $L$ gives an admissible $W$. The quotient map commutes with changes of whitening, which are invertible and preserve closure. Applying \eqref{eq:remote-cone} and \eqref{eq:cone} in these quotient coordinates gives
\begin{equation}\label{eq:quotient-separations}
 \gamma_{\rm loc}=\|v_0\|_G,\qquad
 \gamma_{\rm glob}=\min_{t\in T_0}\|v_0+t\|_G .
\end{equation}
A common noise scale cancels from $\mathcal B$. The shape constraint $\operatorname{cond}_2(W)\le K$ equivalently bounds the condition number of the relative covariance $W^{-1}$.

\begin{theorem}[Sharp replication inflation]\label{thm:inflation}
Define the aperture by its cosine
\begin{equation}\label{eq:reference-aperture}
 c_*=\min_{t\in T_0,\ \|t\|=1} \frac{v_0^\top t}{\|v_0\|},
 \qquad e_K=\frac{K-1}{K+1}.
\end{equation}
For independent-channel exponential reference geometry, $0<c_*\le1$. Over all positive definite covariances with $\operatorname{cond}_2(W)\le K$,
\begin{equation}\label{eq:sharp-inflation}
 \max\mathcal B=
 \left[1-\left\{\frac{(e_K-c_*)_+}{1-e_Kc_*}\right\}^2\right]^{-1}
 \ \le\frac{(K+1)^2}{4K}.
\end{equation}
All covariances in this class retain the local constant if and only if $e_K\le c_*$. For a particular $G$, exactness holds precisely when $Gv_0\in T_0^*$, with the dual cone defined by nonnegative pairings. For $c_*=1$ the inflation is identically one.
\end{theorem}
\begin{proof}
In the diagonal reference geometry the unit-top-jet normal from the subgrid decomposition \eqref{eq:subgrid-contrast} is proportional to $v_0$. It pairs strictly positively with every generator of the compact slice $s/h_0$ in Section~\ref{sec:core}, including the centre direction. Hence its minimum cosine on the normalized generating curve is positive and attained. If each generator $b$ satisfies $v_0^\top b\ge c\|v_0\|\|b\|$ with $c>0$, the triangle inequality extends this bound to every positive sum and its closure. The generator minimum is therefore $c_*$ in \eqref{eq:reference-aperture}. When $n=M$ all rays coincide. For $n>M$ the projected differences span $U$ by linear independence of the constant and sampled exponentials, so $c_*<1$.

Let $a=v_0/\|v_0\|$ and $b$ be any Euclidean unit direction in $T_0$. Minimizing the quadratic on the ray in \eqref{eq:quotient-separations} gives
\begin{equation}\label{eq:ray-loss}
 \min_{\rho\ge0}\frac{\|v_0+\rho b\|_G^2}{\|v_0\|_G^2}
 =1-(-\cos_G(a,b))_+^2 .
\end{equation}
For $c=a^\top b<1$, apply the directed-vector inequality of Lin and Sinnamon \cite[Theorem~2.1 and (2.10)]{linsinnamon} to the Euclidean and $G$ inner products. The ratio of their extreme norm factors is $\sqrt{\operatorname{cond}_2(G)}\le\sqrt K$, so
\begin{equation}\label{eq:directed-distortion}
 \cos_G(a,b)\ \ge\ (c-e_K)/(1-e_Kc).
\end{equation}
Equality is achieved by eigenvalues $1,K$ on $a+b,a-b$, respectively. Parallel vectors retain cosine one. The right side of \eqref{eq:directed-distortion} increases with $c$. Apply it in \eqref{eq:ray-loss} to every cone direction, then choose a generator attaining $c_*$ and extend the bisector metric by the identity on the orthogonal complement and on $L$. This proves the attained maximum in \eqref{eq:sharp-inflation}. When $e_K>c_*$ the extremal ray has positive minimizing coefficient $\rho=-v_0^\top Gb/(b^\top Gb)$. Theorem~\ref{thm:main} realizes its leading loss by finite physical spectra, approximating an infinite-rate contact when needed. For a fixed $G$, zero minimizes \eqref{eq:quotient-separations} exactly when $Gv_0\in T_0^*$. Setting $c_*=0$ in the upper envelope gives the stated ceiling. For fixed $c_*<1$ the maximum is asymptotic to $K(1-c_*)/[4(1+c_*)]$.
\end{proof}

The supplement also calculates the smallest condition number that realizes prescribed remote weights. It projects the desired residual onto the admissible normal directions \cite{wolkowicz}.

\subsection{An endpoint formula on every exponential design}\label{sec:endpointray}
Continue with the diagonal reference covariance $S_0$ and $M=2r$. Let $\ell=-k_*$, $u=\infty$, $A_0(x)=S_0^{-1/2}f(k_*+x)$ and $s_0(x)=P_U(A_0(x)-A_0(0))$. Put $h(x)=x^M/(1+x^M)$ at finite $x$, $h(u)=1$. After projection the first surviving Taylor term is $x^M v_0$, so the normalized curve below is continuous, including at the centre and at infinity:
\begin{equation}\label{eq:projected-kernel}
 \begin{gathered}
 d_0(x)=s_0(x)/h(x)\quad(x\ne0),\qquad d_0(0)=v_0,\\
 K(x,y)=d_0(x)^\top d_0(y),\qquad R(x,y)=K(x,y)/\sqrt{K(x,x)K(y,y)} .
 \end{gathered}
\end{equation}
\begin{theorem}[Endpoint angular aperture]\label{thm:aperture}
The kernel $K$ is strictly totally positive through order $n-M+1$: every ordered minor of these sizes is positive. If $n>M$, $R(0,x)$ is strictly increasing on $[\ell,0]$ and strictly decreasing on $[0,u]$. For the closed remote cone $T_0$,
\begin{equation}\label{eq:endpoint-aperture}
 c_*=\inf_{t\in T_0\setminus\{0\}}\frac{v_0^\top t}{\|v_0\|\|t\|}
     =\min\{R(0,\ell),R(0,u)\}>0 .
\end{equation}
When $n=M$ the quotient has one dimension and $c_*=1$. For $n>M$ one has $c_*<1$. On every such grid, the smaller of the two endpoint cosines determines the worst replication factor in Theorem~\ref{thm:inflation}.
\end{theorem}
\begin{proof}
Write $L$ also for the matrix of lower Taylor vectors. For a strictly ordered $p$-tuple $X$, let $Z(X)$ contain $(A_0(x)-A_0(0))/h(x)$ at noncentral sites and $B_M^0$ at zero. Projecting these columns gives \eqref{eq:projected-kernel}. Applied to the mixed Gram matrix $[L,Z(X)]^\top[L,Z(Y)]$, the Schur determinant identity and Cauchy--Binet \cite[Section~1.1]{pinkus} give
\begin{equation}\label{eq:mixed-gram-minors}
 \det(L^\top L)\det[K(x_i,y_j)]_{i,j=1}^{p}
 =\sum_{|J|=M-1+p}\det[L,Z(X)]_J\,\det[L,Z(Y)]_J .
\end{equation}

\emph{Sign on each time subset.}
Fix $J$ in \eqref{eq:mixed-gram-minors} and first take finite, noncentral sites. Remove the positive row weights and divisors $h(x)$. Adjoin the time-zero row and the centre evaluation column, then add that column to each difference column. Expansion along the added row before these additions recovers the original minor up to positive factors. The resulting collocation determinant has $M$ confluent columns at the centre and $p$ evaluations. Ordering the time parameters $-t$ reverses the rows. The real exponential kernel $e^{xy}$ is extended totally positive \cite[Theorem~10, p.~359]{burbea}; its ordered confluent evaluation determinant thus has fixed nonzero sign. Equivalently, the divided-difference limit has the sign at distinct sites and is nonzero by the exponential zero count with multiplicities. Moving a site across the centre block requires $M$ transpositions, an even number. Thus the sign depends only on $J,p$.

If a site is zero, subtract its lower Taylor terms using the columns of $L$ before dividing by $h(x)$. The remaining column tends to $B_M^0$, and nonsingularity follows from the extra derivative condition. For a site at $u$, the added time-zero row of its evaluation column is one and its other entries vanish. Expansion there leaves $M+p-1$ exponentials subject to $M+p-1$ finite interpolation conditions, including the derivative condition if a site is zero. This determinant too is nonzero, hence retains the limiting sign. The finite endpoint $\ell$ requires no change. Every summand in \eqref{eq:mixed-gram-minors} is now positive for $p\le n-M+1$.

\emph{Ordering the directions.}
For $n>M$ the minor with rows $(a,b)$ and columns $(b,c)$, $a<b<c$, gives
\begin{equation}\label{eq:ordered-cosines}
 0<R(a,c)<R(a,b)R(b,c).
\end{equation}
Off the diagonal $R<1$ by strict positivity of each two-site principal minor. With $a=0$ or $c=0$, \eqref{eq:ordered-cosines} gives the two strict monotonicities. The generator minimum in \eqref{eq:reference-aperture} is therefore the smaller endpoint value in \eqref{eq:endpoint-aperture}. For $n=M$ the quotient has dimension one and the positive one-point entries put every direction on the same ray.
\end{proof}

The product expansion is the discrete case of Karlin's composition formula \cite[(0.4)]{karlincomposition}; for product and bordered minors see \cite[Propositions~1.4 and 1.7]{pinkus}. Duval uses a related anchored determinant for super-resolution certificates \cite[Section~3]{duval}. Here the even confluent centre and the time-zero augmentation make the mixed minors positive on the whole physical interval. On another observed curve, a fixed nonzero sign of each anchored row-subset determinant suffices in \eqref{eq:mixed-gram-minors}. Orders one and two already imply endpoint control. A prescribed covariance can instead select several contacts, including interior rates.

\paragraph{Sharpness over designs.}
How close can a sampling design come to the ceiling $(K+1)^2/(4K)$? When $K>1$, every finite exponential design has a strictly smaller maximum. The ceiling is attained as a supremum over designs. To see this take $r=1$, $k_*=1$ and sampling times $(1/b,1,b)$ with $b>2$. Choose diagonal precisions so that the squared coordinates of the whitened first derivative have weights $p=(1/b,1-2/b,1/b)$. Divide each channel by the positive magnitude of that derivative. In these coordinates, projection off the derivative subtracts the $p$-weighted mean. The second Taylor column becomes $t/2$ and the infinite-rate difference becomes $-1/t$. Their endpoint cosine is the correlation of $t$ and $-1/t$ under $p$. Reciprocal symmetry gives
\[
 m_b=E_p[t]=E_p[1/t]=2-2/b+1/b^2,\qquad
 R(0,\infty)=\frac{m_b^2-1}{b+1-2/b+b^{-3}-m_b^2}\sim\frac3b.
\]
Equation~\eqref{eq:endpoint-aperture} gives $0<c_*\le R(0,\infty)\to0$. Substitution in \eqref{eq:sharp-inflation} gives the claimed supremum. Its strictness at a fixed design when $K>1$ follows from $c_*>0$. All designs attain one at $K=1$.

\section{Divergent loss with fixed measurement variances}\label{sec:fixed}
Consider sampling times $1,2,3$ and the reference rate $k_*=\log2$. The survival displacement $y=e^{-k}-1/2$ records the change in the first channel. Two linear combinations of the raw mean differences remove the first-order change. The contrasts $b_2=(-1,1,0)^\top$ and $b_3=(3/4,-3/2,1)^\top$ then measure the expectations of $y^2$ and $y^3$. Form the matrix $J$ with rows $b_2^\top,b_3^\top$ and write
\begin{equation}\label{eq:contrast-covariance}
 J\Sigma J^\top=\begin{pmatrix}U_2&V_2\\V_2&S_2\end{pmatrix}.
\end{equation}
By \eqref{eq:quotient-precision}, \eqref{eq:contrast-covariance} is the inverse precision in these quotient coordinates. The local change points along $(1,0)$. The nonzero projected changes from individual remote rates have directions $(1,y)$, with $-1/2\le y\le1/2$ including the limiting endpoints. The local formula is exact at leading order precisely when $|V_2|\le 2S_2$. Outside this range a single endpoint $l=\operatorname{sgn}(V_2)/2$ is active. Minimizing over this ray as in \eqref{eq:ray-loss} gives
\begin{equation}\label{eq:wedge-inflation}
 \mathcal B=1+
 \frac{(|V_2|-2S_2)_+^2}{U_2 S_2-V_2^2}.
\end{equation}
Equation~\eqref{eq:wedge-inflation} locates the leading contact at a fixed covariance. The mathematical supplement derives the finite-displacement switch. At endpoint $l=\pm1/2$ its threshold is $c_l(h)=l^{-1}+(1+7\beta)h+O(h^2)$ for fixed query fraction.

\begin{theorem}[A fixed-diagonal singular limit]\label{thm:fixed}
For $0<\epsilon\le1$ take
\begin{equation}\label{eq:fixed-diagonal-family}
 \Sigma_\epsilon=(1-\epsilon)
 \begin{pmatrix}1&7/8&17/32\\7/8&1&7/8\\17/32&7/8&1\end{pmatrix}
 +\epsilon I.
\end{equation}
All variances are one and all pairwise correlations are at most $7/8$. At each fixed $\epsilon$ the replication inflation is exactly
\begin{equation}\label{eq:fixed-inflation}
 \mathcal B(\epsilon)=1+
 \frac{(1-317\epsilon)_+^2}{16\epsilon(81+83\epsilon)} .
\end{equation}
In particular $\epsilon\mathcal B(\epsilon)\to1/1296$. Moreover, for any fixed $0<\lambda<1$ and nonzero query displacements $h=e^{-q}-1/2\to0$ the \emph{finite} distance satisfies, jointly as $\epsilon\downarrow0$,
\begin{equation}\label{eq:joint-separation}
 D_{\Sigma_\epsilon}(\lambda,q)=4\beta h^2[1+O(|h|+\epsilon)],
 \qquad \beta=\lambda/(1-\lambda).
\end{equation}
\end{theorem}
\begin{proof}
The limiting correlation matrix $C$ has null vector $g=b_2-4b_3=(-4,7,-4)^\top$. Its leading two-by-two block is positive definite and the remaining Schur complement vanishes. Hence $C$ is positive semidefinite of rank two. Substituting \eqref{eq:fixed-diagonal-family} into \eqref{eq:contrast-covariance} gives $S_2=(1+243\epsilon)/64$, $V_2=(1-37\epsilon)/16$ and $U_2 S_2-V_2^2=\epsilon(81+83\epsilon)/64$. The active threshold is $1/317$ because $|1-37\epsilon|>(1+243\epsilon)/2$ exactly below this value. Equation~\eqref{eq:wedge-inflation} gives \eqref{eq:fixed-inflation} and its scaled limit.

For the joint lower bound choose $s=-\beta h$ and the measured polynomial $\psi_s(y)=(1-2y)(y-s)^2$, which is nonnegative throughout $[-1/2,1/2]$. Its dual numerator, $\lambda\psi_s(h)-\psi_s(0)$, equals $\delta[1+O(|h|)]$ for $\delta=\beta h^2$. The vector of raw contrast coefficients is $b_*+O(|h|)$, where $b_*=b_2-2b_3$. Since $b_*^\top C b_*=1/16$, its covariance norm is $1/4+O(|h|+\epsilon)$. Dividing the numerator by this norm yields a lower bound uniform up to the singular limit.

For the matching upper bound we choose the endpoint weight so that the residual vanishes exactly in the most precise direction. Put $l=1/2$, $H(y)=y^2(1-4y)$, and set
\begin{equation}\label{eq:singular-witness}
 u=-\beta h-\frac{3\beta h^2}{1-\lambda},\qquad
 p=\frac{\lambda H(h)+(1-\lambda)H(u)}{H(u)+1/4}.
\end{equation}
Place masses $\lambda$, $p$ and $1-\lambda-p$ at $h$, $l$ and $u$, respectively. The denominator in $p$ tends to $1/4$, and $\lambda+(1-\lambda)\beta^2=\beta$, so $p=4\beta h^2+O(|h|^3)$. For sufficiently small nonzero $h$ all three weights are positive and all three rates are finite. Equation~\eqref{eq:singular-witness} enforces $\mathbb E H(y)=0$ because $H(l)=-1/4$. Writing $m_j=\mathbb E y^j$, we obtain $m_2=4m_3$ and
\begin{equation}\label{eq:singular-moments}
 (m_1,m_2,m_3)/h^2=\beta(-1,2,1/2)+O(|h|).
\end{equation}
Indeed the linear terms in $m_1$ cancel, leaving $(-3+2)\beta h^2+O(|h|^3)$, while $m_3=p/8+O(|h|^3)$. In raw coordinates the residual is $m=(m_1,m_1+m_2,3m_1/4+3m_2/2+m_3)$. The exact identity $m_2=4m_3$ puts $m$ in $g^\perp$. Using \eqref{eq:singular-moments} and multiplying $C b_*$ gives
\begin{equation}\label{eq:singular-alignment}
 m/(\beta h^2)=(-1,1,11/4)^\top+O(|h|)=16C b_*+O(|h|).
\end{equation}
On $g^\perp$ the inverse of $\Sigma_\epsilon$ differs from the inverse of $C|_{g^\perp}$ by $O(\epsilon)$ since $C$ is positive definite there. The squared norm of $16C b_*$ in this limiting metric is $16^2 b_*^\top C b_*=16$. Taking the norm in \eqref{eq:singular-alignment} and combining with the dual lower bound proves \eqref{eq:joint-separation} along every joint path for fixed $\lambda$.
\end{proof}

In contrast, the unit-variance AR(1) and equicorrelated three-reading models retain the local leading constant throughout their admissible correlation ranges. The supplement gives the endpoint tests and the effect of covariance calibration uncertainty.

\subsection{Choosing a sampling time and choosing an instrument}
\begin{figure}[ht]
\centering\includegraphics[width=.99\linewidth]{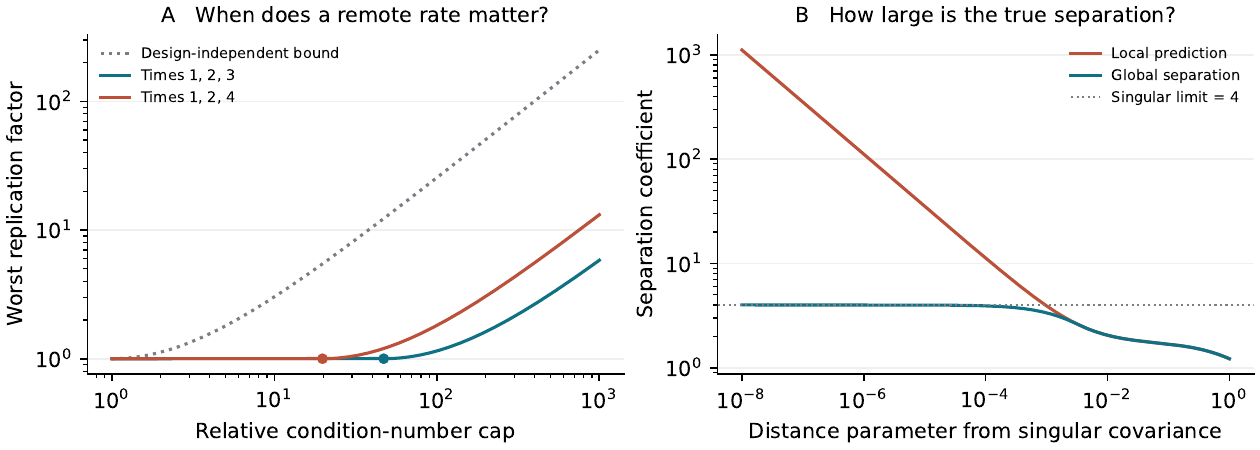}
\caption{Sampling times and channel correlations affect the replication calculation in different ways. Left, the two curves give the largest leading budget ratios on the grids $(1,2,3)$ and $(1,2,4)$ at $k_*=\log 2$ with unit reference covariance. Each dot marks the condition-number cap at which remote rates begin to affect the budget. The dotted line bounds all grids. Right, all three variances remain one as the covariance approaches a rank-two limit. The local separation coefficient diverges, while the global coefficient tends to four. Each point uses the small-displacement limit at fixed covariance.}\label{fig:budget}
\end{figure}

First consider two sampling grids with $r=1$, $k_*=\log2$ and unit reference covariance. Keeping the first two readings at times 1 and 2, we can take the third at time 3 or time 4. Equation~\eqref{eq:endpoint-aperture} gives $c_*^2=1849/2013$ for $(1,2,3)$ and $c_*^2=361/442$ for $(1,2,4)$. At a relative condition-number cap of 100, \eqref{eq:sharp-inflation} gives approximately $1.15$ and $1.81$. Moving the last reading changes how much a remote component can offset the local signal (Figure~\ref{fig:budget}). Each factor compares two budget estimates on the \emph{same} grid. Choosing between instruments by the total number of repeats also requires a noise scale and a cost per repeat.

For that absolute comparison, give both instruments the same cost per replicate and retain the times and centre of Theorem~\ref{thm:fixed}. Give instrument I covariance $I$ and instrument II covariance $16\Sigma_\epsilon$. In survival coordinates the squared local and global constants of instrument I both equal $61/41$, since $S_2=61/16$ and the determinant is $41/16$. For instrument II the squared local constant is $(1+243\epsilon)/[16\epsilon(81+83\epsilon)]$, which diverges as $\epsilon$ decreases to zero. Dividing by \eqref{eq:fixed-inflation} gives its squared global constant, which tends to one, below $61/41$. At sufficiently small positive $\epsilon$, local analysis therefore selects instrument II. The global separation selects instrument I. The specified calibration scales are part of this comparison.

When the calibration parameter $\epsilon$ and the survival displacement $h$ both vary, the finite distance determines the integer replication budget. If $\epsilon\ll h^4$, for instance, inserting the local estimate can give a single replicate even as the physical distance decreases at order $h^2$. The cubic certificate and the finite law in \eqref{eq:singular-witness} bound the distance on both sides. For $\lambda=1/2$, $h=1/2048$ and $\epsilon=h^8$, they enclose $D/(4\beta h^2)$ between $1.00293$ and $1.00295$ after outward rounding. The reproduction files give both exact squared bounds.

\FloatBarrier
\section{Which observation kernels give the same collision law?}\label{sec:r2kernel}
A different instrument may respond to the same physical rates through a smooth curve $f$ other than an exponential. Two features of that curve govern the answer. Near $k_*$ its first $M$ Taylor vectors must distinguish the successive orders of a collision. Across the full rate interval there must be a linear combination of the measured channels that vanishes at the centre and is strictly positive elsewhere. We call this combination a \emph{positive witness}. It prevents distant rates from cancelling the local signal completely.

Here $B_j=f^{(j)}(k_*)/j!$ uses the raw readings. We use the scales in \eqref{eq:collision-scale} and measure $H$ in the physical rate coordinate. For $q=k_*+z$, let $D_E(a,q)$ be the infimum of $\|\int f\,d\mu-\sum_i w_i f(k_*+x_i)\|_E$ over all probability laws on physical rates satisfying $\mu\{q\}\ge a$. The quotient norm minimizes over the first $M-1$ Taylor directions. Generalized-moment recovery uses related positive certificates \cite[Theorem~2.1]{decg}. Here the certificate controls a distance at fixed query mass, and the norm enters through the quotient.

\begin{theorem}[Positive witness and local jets]\label{thm:witness}
Let the physical interval have a compact interval closure $K$ with continuous channel extensions and dense physical sites. Use the physical rate as a coordinate on a neighbourhood of the interior centre $k_*$ in this compactification. In particular, physical points outside that neighbourhood cannot approach the centre through a second part of the compactification. Suppose $f$ is $C^{M}$ near $k_*$, $M=2r$, the vectors $B_1,\ldots,B_M$ are independent, and some measured potential
$h(k)=u^\top(f(k)-f(k_*))$ has a zero of order $M$ at $k_*$, with positive top coefficient, and is strictly positive on $K\setminus\{k_*\}$ including its added endpoints. Let $\|\cdot\|_E$ be any fixed norm on the data. In the quotient $X=\mathbb R^n/\operatorname{span}(B_1,\ldots,B_{M-1})$ with its induced norm let
\[
 v=[B_M],\quad s(k)=[f(k)-f(k_*)],\quad T=\overline{\operatorname{cone}}\{s(k):k\in K\}.
\]
Then $\gamma=\min_{t\in T}\|v+t\|_X>0$ and
\begin{equation}\label{eq:kernel-distance}
 D_E(\lambda\omega,q)=\beta d^2[\gamma+O(H+\Omega(C H))].
\end{equation}
Here $\Omega(a)$ is a local modulus of continuity for $f^{(M)}$ (one may use its oscillation within distance $a$ of the centre). The constants are independent of relative gaps, positive weights and $\lambda$ in a fixed compact subset of $(0,1)$. Locally Lipschitz $f^{(M)}$ gives $O(H)$. A finite physical recovery sequence uses the query, $r$ other local sites and at most $n-M$ remote sites. The dual formula maximizes $b^\top B_M$ over $\|b\|_{E,*}\le1$, $b$ annihilating the lower jets, and $b^\top(f(k)-f(k_*))\ge0$ on $K$.
\end{theorem}
\begin{proof}
Normalize $u^\top B_M=1$. In the quotient the normalized generators $s(k)/h(k)$
extend continuously to $v$ at the centre. Their compact convex hull lies in
$u^\top s=1$ and generates $T$. Consequently $\gamma\ge1/\|u\|_{X,*}>0$ and
a minimum exists. Separate $T$ from the open norm ball of radius $\gamma$
centred at $-v$. Scaling the supporting functional to $\|b\|_{X,*}=1$
gives $b^\top v=\gamma$, $b^\top T\ge0$ and $b^\top t^\circ=0$ at a minimizer.
Pulled back to the data space, $b$ has dual norm one and annihilates the lower jets.
Conversely every admissible functional bounds the distance from below, giving the stated dual formula.

The exposed face lies in a space of dimension $n-M$ and excludes $v$.
Conical Carath\'eodory therefore represents $t^\circ$ by at most $n-M$ remote
generators with coefficients $c_l>0$. A minimum-norm lift has the form on the
left of \eqref{eq:optimal-lift}, using raw jets and raw channel differences;
its data norm equals $\gamma$. This argument only requires existence of
a supporting functional and of a minimum-norm lift.

Apply Lemma~\ref{lem:local-completion} with the lower coefficients of the lift
and $c=\sum_l c_l$. With $F(x)=f(k_*+x)$, Lemma~\ref{lem:hermite-response} gives \eqref{eq:local-response} for
the mean of its local part. Combining it with the remote atoms as in
Theorem~\ref{thm:main}, and approximating each added endpoint within $H$ in
data norm by a physical site, gives a feasible mean difference of norm at
most $\delta[\gamma+O(E_H)]$.

For the reverse bound take $g=b^\top(f-f(k_*))$ and the stated witness $h$
in \eqref{eq:global-certificate}, with the same physical chart.
Then $\|b_\psi\|_{E,*}\le1+PH$ for a fixed $P$. Repeating
\eqref{eq:certificate-bound} and using \eqref{eq:kernel-energy} gives
\[
 (1+PH)\bigl\|\textstyle\int f\,d\mu-\sum_i w_i f(k_*+x_i)\bigr\|_E
 \ge \delta[\gamma-(1+2\beta)(\Omega_g(CH)+C' H)] .
\]
Here $\Omega_g$ bounds the oscillation of the top derivative of $g$ around its
centre value and is bounded by a fixed multiple of $\Omega$. This proves \eqref{eq:kernel-distance}.
\end{proof}

One can also ask how much mass fits at the query when the experiment specifies a tolerance. Inverting \eqref{eq:kernel-distance}, the maximum mass in a reference-centred norm ball of radius $\eta$ satisfies $A_\eta/\omega=\xi/(1+\xi)+O(H+\Omega(CH))$, where $\xi=\eta/(\gamma d^2)$ stays in a fixed compact subset of $(0,\infty)$. Invert the increasing map $\lambda\mapsto\lambda/(1-\lambda)$ by bracketing its inverse on that compact set and using the upper construction for the physical side. This covers weighted boxes and ellipsoids with their own sharp constants. More generally, if the measurement perturbations lie in dilates of a fixed compact convex body with zero in its interior, the same proof applies with its Minkowski functional. Here the separating functional has support function one and the positive homogeneity and triangle inequality used above remain valid. Working in the original measurement geometry preserves the coefficient in this calculation.

A zero-count criterion gives a useful way to verify the hypotheses. If the constant and $M$ independent channels form an extended Chebyshev space with the endpoint count included, a measured contrast with an $M$-fold zero at the centre has constant sign elsewhere. Alternatively one can exhibit a positive witness directly. The supplement gives the subgrid test for independent channels, examples of failure and its application to a rational response. The following result uses the pole structure of that response to determine an exact finite-error bound.

\subsection{Which corner of the Stieltjes measurement bands hides the most mass?}\label{sec:rationalcorner}
For Stieltjes channels, a common positive denominator converts rational quadrature
to polynomial quadrature \cite{gautschi,vanassche}. The fixed-moment bound on
a prescribed atom is classical \cite{schmudgen,didiomoment,simoncd}. The previous
kinetic result for consecutive exponential readings already gives an alternating
extremal corner, an inverse-Gram formula and a signed spacing correction
\cite[Theorem~3 and Appendix~B.3]{baseline}. For general power-reading boxes,
the same work gives an alternating selected-row formula, including zero widths
\cite[Theorem~S3]{baseline}. Here the signs follow from pole
residues in the raw reading coordinates. A support test determines when the
corner gives a physical extremizer, and a finite inequality bounds the spacing error.

Index the $m=2r$ strictly increasing positive sampling times from one to $m$, and write $F_j(\mu)=\int(1+t_jk)^{-1}\,d\mu(k)$ and $\mu_0=\sum_i w_i\delta_{x_i}$ for the raw readings and reference law. Write $D(X)=\prod_{j=1}^m(1+t_jX)$, and denote its roots (the channel poles) by $p_j=-1/t_j$. Take $r$ reference sites $x_1,\ldots,x_r$ and one query $z$ in a fixed interval $[a,b]\subset(0,\infty)$. Competing probabilities range over the full physical half-axis $[0,\infty)$, or its one-point compactification. The interval $[a,b]$ bounds only the reference and query. Here the sites are physical rates, without centring. Let $w_i>0$, $\sum w_i=1$, $\widetilde w_i=w_i/D(x_i)$, and calculate $\omega,d$ using $\widetilde w_i$ in place of $w_i$ (use these tilted weights at their actual scale). Define
\begin{equation}\label{eq:stieltjes-functional}
 L_0(p)=\sum_i\widetilde w_i p(x_i),\qquad
 \mathcal P(p)=\sum_j\frac{\sigma_j p(p_j)}
   {|\prod_{l\ne j}(1-t_l/t_j)|},\qquad L_*=L_0+\eta\mathcal P .
\end{equation}
The leading term and its first correction use $R_i=P/(X-x_i)$, $C=\mathcal P(P^2)$, $C_i=-\mathcal P(R_i P)$,
$\pi_i=d^2/[\widetilde w_i (z-x_i)^2 P'(x_i)^2]$,
$\epsilon=\max_i|z-x_i|\sqrt{\pi_i}$ and $\xi=\eta C/d^2$. Here $\epsilon$ measures weighted spacing and $\xi$ compares the measurement tolerance with the collision scale. Denote $L_*(X^{i+j})_{0\le i,j\le r}$ by $G_*$ and $(1,z,\dots,z^r)^\top$ by $v_z$.

\begin{theorem}[Alternating Stieltjes corner]\label{thm:cauchycorner}
For the stated fixed design, $0\le\sigma_j\le M_1$, $\max_j\sigma_j\ge c_0>0$, distinct reference sites, $z\notin\{x_i\}$, and $\xi$ in a compact subinterval of $(0,\infty)$, the following hold uniformly as $\epsilon\to0$. The maximum probability $A$ at $z$ subject to the raw measurement bands $|F_j-F_j(\mu_0)|\le\eta\sigma_j$ is attained by a unique probability with the query and $r$ other finite positive sites. Its measured vector is $F_j(\mu_0)+(-1)^j\eta\sigma_j$, and
\begin{equation}\label{eq:stieltjes-corner}
 A=\frac{D(z)}{v_z^\top G_*^{-1}v_z},\qquad
 \frac{A}{D(z)\omega}=
 F(\xi)-2F(\xi)^2\sum_i\pi_i(z-x_i)\frac{C_i}{C}
 +O(\epsilon^2),\qquad F(\xi)=\frac{\xi}{1+\xi}.
\end{equation}
\end{theorem}
\begin{proof}
\emph{The matrix bound.}
Write $A_j=\prod_{l\ne j}(1-t_l/t_j)$. For any polynomial $p$ of degree
at most $2r$, the partial fraction coefficient of $(1+t_jX)^{-1}$ in $p/D$
is $p(p_j)/A_j$, and the constant term is its limit at infinity.
Since $A_j$ has $2r-j$ negative factors, its sign is $(-1)^j$.
Consequently the raw corner $Y_j^*=F_j(\mu_0)+(-1)^j\eta\sigma_j$
has tilted functional \eqref{eq:stieltjes-functional}. Its extra evaluations
lie at negative poles, and $L_*(D)=1$ because $\mathcal P(D)=0$.
The $r$ reference sites and any active pole give $G_*\succ0$ for every $\eta>0$.
For any feasible vector $Y$ let $G(Y)$ be its Gram matrix obtained by evaluating
$X^{i+j}/D$ through the same partial fractions. If its physical law has atom
$A'$ at $z$, positivity on squares gives
\begin{equation}\label{eq:stieltjes-order}
 G_*-G(Y)=\sum_j\frac{Y_j^*-Y_j}{A_j}v_{p_j}v_{p_j}^\top\succeq0,\qquad
 G(Y)\succeq\frac{A'}{D(z)}v_zv_z^\top .
\end{equation}
Both inequalities include compactified laws, since $p^2/D$ has a
nonnegative limit at infinity. Testing \eqref{eq:stieltjes-order} on
$G_*^{-1}v_z$ bounds $A'$ by the first expression in \eqref{eq:stieltjes-corner}
at any tolerance. Attainment requires a separate construction.

\emph{The spacing correction.}
Set $d_s=P(z)\sqrt{\omega}$, so $d_s^2=d^2$. Write
\[
 e_i=\sqrt{\omega}\,\ell_i(z)/\sqrt{\widetilde w_i},\quad
 b_{ji}=\frac{d_s}{\sqrt{\widetilde w_i}\,P'(x_i)(p_j-x_i)},\quad
 u_j=\frac{\sigma_jP(p_j)^2}{C|\prod_{l\ne j}(1-t_l/t_j)|}.
\]
Thus $\|e\|=1$, $\sum_j u_j=1$ and $u_j\ge0$. On the section $\sqrt{\omega}\,Q(z)=1$ every polynomial of degree at most $r$ has the unique form
\[
 Q=(1-e^\top c)P/d_s+\sum_i c_i\ell_i/\sqrt{\widetilde w_i}.
\]
Its squared Gram norm is
\begin{equation}\label{eq:pole-energy}
 J(c)=\|c\|^2+\xi\sum_j u_j[1-(e-b_j)^\top c]^2.
\end{equation}
By the Christoffel variational principle \cite[Theorem~9.2]{simoncd},
$V=(\omega v_z^\top G_*^{-1}v_z)^{-1}=\min J$. Equivalently this follows
by Cauchy--Schwarz in the $G_*$ inner product.

Write $F=F(\xi)$, $\bar b=\sum_j u_j b_j$ and $R=\sum_j u_j\|b_j\|^2$. Completing squares in \eqref{eq:pole-energy} gives
\[
 J(c)-F-2F^2 e^\top\bar b+F^2R
 =\sum_j u_j\{\|c-F(e-b_j)\|^2+
    \xi[1-(e-b_j)^\top c-F/\xi]^2\}.
\]
Taking $c=Fe$ for the upper bound gives
\begin{equation}\label{eq:pole-remainder}
 -F^2R\ \le\ V-F-2F^2 e^\top\bar b\ \le\ \xi F^2R.
\end{equation}
The definition of the pole weights gives $e^\top\bar b=-\sum_i\pi_i(z-x_i)C_i/C$. Furthermore $|b_{ji}|\le\epsilon/a$ and $R\le r(\epsilon/a)^2$. Thus \eqref{eq:pole-remainder} bounds the absolute remainder by $F^2\max(1,\xi)r(\epsilon/a)^2$ at every positive tolerance for the inverse-Gram value. It bounds the physical error wherever the corner is attained.

\emph{Locating the physical sites.} For the minimizing coefficient $c$, the same identity and $\|c-Fe\|^2\le2\|c-F(e-b_j)\|^2+2F^2\|b_j\|^2$ yield $\|c-Fe\|^2\le 2F^2(2+\xi)R$. Also $\|c\|\le\sqrt{\xi}$ by comparison with $c=0$. If
\[
 2F^2(2+\xi)r(\epsilon/a)^2<[(1-F)/2]^2,\qquad
 r\epsilon\sqrt{\xi}<a(1-F)/2 ,
\]
then $s=1-e^\top c>(1-F)/2$ and the monic normalization of the minimizing polynomial has the form $Q=P+\sum_i a_iR_i$ with $|a_i|\le\sqrt{\xi}\epsilon/s$. Both inequalities hold uniformly for sufficiently small $\epsilon$ when $\xi$ stays in a compact subinterval of $(0,\infty)$.

The query is distinct from the roots because the reproducing polynomial has positive value at $z$. Let $U=(X-z)Q$. Reproduction gives $L_*(Uv)=0$ for $\deg v\le r-1$. If $U$ had a repeated real root or nonreal conjugate pair, division by the corresponding monic quadratic $g_2$ would give $L_*(g_2 (U/g_2)^2)>0$, contradicting orthogonality. The strict inequality follows by writing $g_2$ as the square of a linear polynomial, plus a positive constant for a nonreal pair, and applying Gram positivity. Thus $U$ has $r+1$ simple real roots. For $Q(y)=0$, either $y=x_i$ or $1\le\sum |a_i|/|y-x_i|$. Every root thus lies within $r\max_i|a_i|<a$ of a reference site and is strictly positive, regardless of the mutual gaps.

Division by $U$ now gives an exact quadrature for $L_*$ to degree $2r$ on these $r+1$ nodes. Its weights are strictly positive, being $L_*$ of squares of the cardinal polynomials. Multiplying each quadrature weight by $D$ at its node gives physical positive mass with sum $L_*(D)=1$ and the claimed raw readings. Reproduction gives the query weight $D(z)/(v_z^\top G_*^{-1}v_z)$.

\emph{Optimality and uniqueness.} The function $D(z)Q(k)^2/[D(k)Q(z)^2]$ bounds the indicator of the query from above on the half-axis and equals one at $z$. Because all roots are positive, $Q(p_j)\ne0$ at every negative pole, so the channel coefficients have the strict alternating signs from \eqref{eq:stieltjes-order}. At the added point at infinity take the ratio of leading coefficients, with $\operatorname{lc}(D)=\prod_{j=1}^{m}t_j$. For a compactified competitor $\nu$ with $\theta=\nu\{\infty\}$, integrating the majorant then gives
\begin{equation}\label{eq:endpoint-penalty}
 \nu\{z\}+\theta\,\frac{D(z)\operatorname{lc}(Q)^2}{\operatorname{lc}(D)Q(z)^2}\le A_\eta .
\end{equation}
Here $A_\eta$ is the corner value $A$ at tolerance $\eta$. Since $Q^2$ and $D$ both have degree $2r$, the endpoint coefficient is strictly positive. Hence \eqref{eq:endpoint-penalty} forces every optimizer to have zero mass at infinity. It also requires the same raw corner, and all remaining mass must lie at the roots of $Q$. The cardinal polynomials fix those weights uniquely. This realizes the matrix value, and \eqref{eq:pole-remainder} gives the expansion in \eqref{eq:stieltjes-corner}.
\end{proof}
At finite tolerance the same corner is physically attained when the reproducing polynomial has degree $r$ and all its roots lie on the positive physical axis. The supplement gives an equivalent moment-matrix support test and examples that distinguish general moment duality from the alternating raw-channel signs in this theorem.

\section{From a separation distance to a statistical decision}\label{sec:statistics}
Write $m(\mu)=\int f\,d\mu$ for the raw mean, as in \eqref{eq:kinetic-readings} for exponential channels. For a finite experiment let $\mathcal M=\operatorname{conv}\{f(k):k\in K\}$, the compact set of means on the extended rate axis. Means of finite-rate laws are dense in this set because the response at infinity is the limit of responses at finite rates. Assigning mass $a$ to the query leaves mass $1-a$ to distribute freely. The set of competing means therefore has closure $C_a=af(q)+(1-a)\mathcal M$, including $a=0,1$. Carath\'eodory's theorem represents every point of $C_a$ by the query and at most $n+1$ additional sites on the compactified axis. Projection in the noise metric picks a unique nearest mean, though different spectra can have that mean. In the original measurement coordinates its distance from the reference is
\begin{equation}\label{eq:finite-distance-dual}
 D_\Sigma=\max_{\|b\|_\Sigma\le1}
  \left[ a\,b^\top f(q)+(1-a)\min_{k\in K} b^\top f(k)-b^\top m_0\right],
 \quad m_0=m(\mu_0),\quad \|b\|_\Sigma^2=b^\top\Sigma b .
\end{equation}
A contrast $b$ of noise norm at most one gives a lower bound by Cauchy--Schwarz. For positive distance, the separating direction from the reference to its nearest competitor in whitened coordinates realizes equality. At zero distance take $b=0$. Thus \eqref{eq:finite-distance-dual} also gives the infimum over physical rates.

Now suppose one repetition records the full Gaussian vector. We observe the average of $N$ independent, identically distributed repetitions with mean $m$ and known covariance $\Sigma$ per repetition. The average has covariance $\Sigma/N$. The null mean is $m_0$, and each competing population puts at least the required fraction at the query. We take risk to be the larger of the type-I error and the worst type-II error. Write $\Phi$ for the standard normal distribution function. The minimax risk and the smallest positive integer budget for targets $\alpha,\beta_2\in(0,1)$ with $\alpha+\beta_2<1$ are
\begin{equation}\label{eq:replication-budget}
 R_N^*=\Phi(-\sqrt{N}D_\Sigma/2),\qquad
 N_{\min}=\left\lceil
 \frac{(\Phi^{-1}(1-\alpha)+\Phi^{-1}(1-\beta_2))^2}{D_\Sigma^2}
 \right\rceil\quad(D_\Sigma>0).
\end{equation}
The Gaussian closest-pair test for disjoint convex compact mean sets \cite[Section~2.3.1]{gjn} applies to $\{m_0\}$ and $C_a$ with covariance $\Sigma/N$. Along the unit whitened projection normal the mean shift is at least $\sqrt N D_\Sigma$ in standard-error units, with equality at the nearest mean. The midpoint gives the risk in \eqref{eq:replication-budget}; threshold $\Phi^{-1}(1-\alpha)$ gives the budget by the simple-pair likelihood ratio. A compact contact at infinity has the same least-favourable limit by total variation continuity of Gaussian translations. At $D_\Sigma=0$ a fair random decision attains risk $1/2$ and the target pair needs an infinite budget.

For a finite example, take times $(1,2)$, channel standard deviations $(0.10,0.09)$ and correlation $0.70$. The reference rate is $\log 2$ and the alternative must put half its signal at $\log 2+0.35$. The finite distance is about $0.241898$. At size $0.05$ and power $0.80$, \eqref{eq:replication-budget} gives $106$ independent two-reading vectors. Using the leading small-displacement distance $0.41295$ instead gives $37$. The two budgets concern the same noise and target errors. Their difference measures the cost of using the asymptotic distance at this displacement.

With $\delta=d^2\lambda/(1-\lambda)$, \eqref{eq:collision-distance} and \eqref{eq:replication-budget} show that the product $\sqrt N\delta$ determines the transition in power. When it tends to zero, to $c\in(0,\infty)$, or to infinity, the risk tends to $1/2$, $\Phi(-c\gamma/2)$, or zero, respectively. In the last regime the normal tail gives $-\log R_N^*/(N D_\Sigma^2)\to1/8$. With weights and scaled site and query separations bounded below in a fixed collision pattern, $d^2\asymp H^{2r}$ and $N_{\min}\asymp H^{-4r}$. For a cluster with several distinct gap scales, the factor $(d^2)^{-2}$ retains those gaps and the reference weights.

This budget takes the reference mean as known. When an independent reference average has sample size $N_0$ and per-repetition covariance $\Sigma_0$, differencing the two averages gives covariance $\Sigma/N+\Sigma_0/N_0$. If two composite hypotheses share a mean with the same observation law, their two errors at that law sum to at least one.

\paragraph{A confidence bound for a rate window.}
An experimenter may choose a range of rates after inspecting the readings. To cover such a range, start with one confidence region for the entire mean vector. For a nonempty feasible compact convex region $L$ and a closed set of rates $J\subset K$, the greatest compatible fraction is $U_L(J)=\max_{m(\mu)\in L}\mu(J)$ on the compactified space. The support function $h_L(b)=\max_{m\in L}b^\top m$ records the largest contrast allowed by the region. Then
\begin{equation}\label{eq:window-dual}
 U_L(J)=\inf_{c+b^\top f(k)\ge {\bf 1}_J(k)\;(k\in K)}[c+h_L(b)] .
\end{equation}
The proof uses the set of pairs $(m(\mu),s)$ with $0\le s\le\mu(J)$. This convex set is compact by upper semicontinuity of mass on a closed set. For $u>U_L(J)$ it is disjoint from $L\times[u,\infty)$. Strict separation gives a positive coefficient on mass: an upward-unbounded interval fixes the orientation and a feasible mean rules out coefficient zero. Dividing by this coefficient gives an affine majorant with objective below $u$. Integrating any such majorant proves the reverse bound. The dual value is an infimum, including at boundary means where a minimizing slope may fail to exist. For the primal maximum, the finite-dimensional barycentre theorem and Carath\'eodory applied to $(f,{\bf1}_J)$ give a representative with at most $n+2$ atoms. The upper bound covers every finite-rate law. If a compact maximizer uses infinity, approximating it by a finite rate can perturb an exactly constrained mean.

Under the Gaussian model, an ellipsoid centred at the observed average with squared Mahalanobis radius $\chi^2_{n,1-\alpha}/N$ covers the true mean with probability $1-\alpha$. By \eqref{eq:window-dual}, the same event covers the mass bounds for all closed windows, including windows selected from the data. If a deterministic calibration error belongs to a known compact symmetric set $S$, enlarge the region to $L+S$ and add $h_S$ to its support function. Here randomness enters through the measured average. The separation in Theorem~\ref{thm:main} is determined by the specified reference and instrument.

For independently recorded photon counts, a Poisson likelihood comparison instead uses exposure-weighted curvature at the reference. Its leading separation and hypotheses are derived in the mathematical supplement. Formula~\eqref{eq:replication-budget} counts independent Gaussian vectors.

\paragraph{When the unit of cost is one scalar reading.}
With independent scalar readings, the optimal allocation is the classical $c$-optimal regression design \cite{elfving,dette}. Here positivity makes it optimal against all mixtures satisfying the mass requirement. For one reference rate and constant scalar noise, use times $k_*t=0.46306,2.86242$ in proportions $0.35944,0.64056$. At $k_*=\log2$, noise $0.1$, displacement $0.06$, required fraction $1/2$, size $.05$ and power $.80$, the nominal scalar budget is $87\,958$, compared with $364\,342$ under equal allocation at $(1,2)$. The supplement derives the allocation; after rounding the counts, recompute their sampling covariance.

\section{What the calculations and photon data resolve}\label{sec:checks}
Rational bounds test the collision formula at finite separations. Gaussian simulations evaluate the replication budget. Photon data illustrate mass inference for a lifetime window.
\paragraph{Exact checks for nested collisions.}
The nested-cluster tests put the query either outside the cluster or very close to a reference site. A nonnegative squared polynomial gives the continuous-axis lower bound. Positive moment and interval-localizing matrices certify a physical competitor for the upper bound. The supplement gives the sites, weights and certificate construction.
\begin{table}[H]
\centering
\caption{Finite distance divided by its collision prediction at $h=1/1024$ and $\lambda=1/2$. The endpoints enclose the continuous-rate optimum.}\label{tab:nested}
\begin{tabular}{ccc}\toprule
Order $r$&Near-site query&Exterior query\\\midrule
1&$[1.0000000006,1.0000000007]$&$[1.0013020,1.0013047]$\\
2&$[1.0010232,1.0010236]$&$[1.0041042,1.0041125]$\\
3&$[1.0011243,1.0011245]$&$[1.0033806,1.0033845]$\\\bottomrule
\end{tabular}
\end{table}
For every entry in Table~\ref{tab:nested}, the leading prediction is within half a percent of the finite distance. All $54$ cases include exact rational certificates. In the separate correlated cubic calculation a feasible three-atom distribution and a globally nonnegative cubic give independent bounds in $24$ cases (Figure~\ref{fig:transition}). Here the least separated competitor has a contribution from a distant rate. Five further exact rational constructions verify prescribed contact patterns, including an interior site at survival coordinate $1/3$ on the irregular grid $(1,3,4,7)$. Polynomial division and strictly positive Bernstein coefficients verify positivity on the full interval in each case.

\paragraph{Held-out detection.}
In nine synthetic two-reading Gaussian experiments, the reference rate was $\log 2$, times were $1,2$, the marginal single-vector noise scales were $.10,.09$, and the correlations were $-.60,0,.70$. Query displacements were $.06,.20,.35$. For each configuration we used the two-site mixture that minimizes the distance while placing half the signal at the query. The finite-distance design targeted size $.05$ and power $.80$. There were $40\,000$ independent draws for calibration and $40\,000$ held-out draws under each hypothesis per configuration. Across the nine scenarios the matched test achieved power $.795$--$.802$. A test of lack of fit to the best one-rate curve gave $.673$--$.700$, and the omnibus test of the known mean gave $.593$--$.600$. Their held-out sizes were respectively $.048$--$.051$, $.047$--$.053$ and $.048$--$.052$. The matched test uses prior specification of the query, its minimum mass and the reference population. The simulation files report per-configuration uncertainty. At displacement $.35$ the exact distance was $59$--$62\%$ of its leading approximation. These two-channel simulations test the finite-distance budget. The three-channel certificates test the separate remote-rate effect.

\paragraph{Photon subsampling and the target population.}
Kaye and colleagues measured a mixture of two fluorescent dyes and subsampled one master photon acquisition \cite{kaye}. We used the first archived histogram at each of two prespecified counts. Ten equal post-response gates give nine ratios to the first gate. For a static nonnegative mixture, those ratios are moments of $X=\exp(-0.625419675\,\mathrm{ns}/\tau)$ under weights proportional to first-gate signal. We bounded the smallest possible signal fraction at lifetimes in the open interval $(1,8)$ ns. A constant background can contribute at $X=1$. The nine ratios share their denominator, so simultaneous calibration is required.

\begin{table}[!ht]
\centering
\caption{Minimum fraction of first-gate signal at lifetimes strictly between 1 and 8 ns. The two upper rows condition on the finite acquisition. The two lower rows assume independent photons.}\label{tab:fluor}
\begin{tabular}{lrr}\toprule
Calibration and estimand & $12\,800$ photons & $100\,000$ photons\\\midrule
Hoeffding bands, master gate proportions & $0.00\%$ & $54.49\%$\\
KL tail bounds, master gate proportions & $6.95\%$ & $59.87\%$\\
Clopper--Pearson, independent-photon population & $25.71\%$ & $65.89\%$\\
Joint multinomial, independent-photon population & $[13.15,13.18]\%$ & $[47.47,47.50]\%$\\\bottomrule
\end{tabular}\end{table}
Table~\ref{tab:fluor} reports lower bounds on first-gate signal. Brackets in the last row enclose the numerical value of the optimized lower bound. Scalar lower bounds are rounded down to two decimal places. The first two rows condition on the finite master, subsampling without replacement and the total for each gate pair. The KL bound raises the higher-count result from $54.49\%$ to $59.87\%$ for the same target.

The last two rows refer to independent draws from an underlying photon population. The joint multinomial calculation uses a Dirichlet predictive mixture to construct a finite-sample confidence region for the ten gate proportions. A global tangent inequality and an admissible physical spectrum bracket the optimum. Each calibration controls failure across both counts. The Hoeffding union bound is $36e^{-7}$, the KL and Clopper--Pearson bounds are each $36(0.00091188)$, and the joint multinomial bound sums two errors of $18(0.00091188)$. These bounds give at least $96.71\%$ simultaneous coverage for each method under its stated sampling model.

Interpreting an empirical gate proportion as signal from a kinetic population requires a compatible instrument response. For instance, a thinned empirical parent in the archive violates the log-convexity required of an exact positive exponential mixture. The two histograms quantify lifetime-window uncertainty under the stated model and sampling schemes. Their shared gate denominator induces dependence within each vector. A correlated Gaussian validation would use independent full-vector acquisitions of calibrated decay standards, a prespecified reference and query, and a separate set of calibration runs to estimate the within-vector covariance. Held-out acquisitions could then assess the common-covariance approximation and the finite-distance test at the planned replication count.

\section{What the resolution limit means for an experiment}
For independent exponential channels, local derivatives give the leading distance against all positive competitors. In the three-reading example, inserting \eqref{eq:shear-coefficient} into \eqref{eq:replication-budget} increases the leading budget fivefold. At size $0.05$, a local budget for $0.80$ power instead gives limiting worst-case power $0.297$. At finite displacement, use the distance to the full set of competing means for the exact Gaussian budget.

Sampling times and reference precisions fix the angle in Theorem~\ref{thm:aperture}. The condition-number cap fixes the metric class in Theorem~\ref{thm:inflation}. Their joint prediction is a relative cost. Comparing absolute costs also requires the noise scale and a common unit of measurement effort. For Stieltjes readings, Theorem~\ref{thm:cauchycorner} gives the largest mass compatible with separate error bands when the extremal nodes are physical.

The uniform collision law holds for a fixed grid, interior centre and covariance, with normalized mass fractions in a compact subset of $(0,1)$. Theorem~\ref{thm:fixed} treats a specific moving covariance. A changing grid, a centre approaching zero, or covariance estimation on the collision scale requires further analysis. The photon example addresses lifetime-window uncertainty in a single acquisition. Prediction for a new sample requires independent calibration.

\subsection*{Verification methods}
OpenAI Codex assisted in developing proof arguments and implementing formal and numerical checks. Verification uses finite-rate recovery laws for upper bounds and contrasts of the raw readings for lower bounds. The mathematical supplement maps the seven numbered results to Lean~4 declarations and records their assumptions and the scope of the kernel checks. The Gaussian verification treats randomized decisions based on the average of independent full-vector measurements. Analytic proofs cover the full moving switching curve, the continuous sampling menu, chi-square calibration and the Poisson likelihood calculation.

\section*{Data availability statement}
{
The fluorescence inputs come from the archived photon acquisition of Kaye and colleagues \cite{kaye} at the \href{https://github.com/bryankaye1/bayesian-analysis-of-fluorescent-lifetime-data/tree/f0db816995ea2aede852547dee251d82be36492e/low_photon}{pinned upstream revision}. The accompanying replication package provides scripts, formal proofs and input checksums. Controlled calculations include 18 critical-shear cases, 90 near-singular configurations and 216 Stieltjes configurations. In the last group the support test certifies physical attainment in 168 cases. The remaining cases quantify the accuracy of the matrix calculation.\par \href{https://github.com/xarryzero/statistical-kinetic-resolution}{Software repository}. \href{https://doi.org/10.5281/zenodo.24756587}{Software release}. \href{https://doi.org/10.5281/zenodo.24756586}{Software collection}. \href{https://doi.org/10.5281/zenodo.24756333}{Article DOI}.
}

\section*{Acknowledgements}
{\emph{Author contributions.} Kaizhe Zhang led the mathematical derivations and wrote the manuscript. Mingkang Zhao reviewed the derivations, checked the arguments and contributed to the writing.

\emph{AI disclosure.} Generative AI assisted with mathematical exploration, proof and computation checks, literature searches and manuscript editing. The AI tools used included GPT-6.2 Ultra and Gemini Neon.}

\end{document}


\maketitle
\noindent\emph{Accompanying article.} Global statistical resolution of positive kinetic mixtures under correlated measurements.

Supporting derivations, finite-displacement certificates, formal proof interfaces and provenance for the experimental and computational results. Unprefixed theorem and equation numbers refer to the main article.

\section{Notation}
\renewcommand{\arraystretch}{1.12}
\begin{tabularx}{\linewidth}{@{}lX@{}}
\toprule
Symbol & Experimental role\\
\midrule
\(t_i,k_*,q\) & Sampling time, cluster centre and queried physical rate.\\
\(r,n,M\) & Number of reference sites, channels per vector and derivative order \(M=2r\).\\
\(x_i,z,H\) & Reference and query offsets from \(k_*\), and the largest absolute offset.\\
\(w_i,\omega,\lambda\) & Reference weights, mass scale at the query and the required fraction of that scale.\\
\(d^2,\beta,\beta_2\) & Collision scale, multiplier \(\lambda/(1-\lambda)\) and target type-II error.\\
\(\Sigma,S_0,W\) & Covariance per full-vector repetition, diagonal reference covariance and precision in baseline coordinates.\\
\(B_j,V,\Pi\) & Taylor coefficient including \(1/j!\), lower-jet span and projection off that span.\\
\(T,\gamma,D_\Sigma\) & Closed cone of positive corrections, sharp coefficient and finite-experiment separation.\\
\(G,c_*,e_K\) & Quotient precision, minimum endpoint cosine and distortion parameter.\\
\(h,\epsilon\) & Survival displacement and covariance parameter in the singular example.\\
\(D(X),C,\epsilon\) & Stieltjes denominator, quantity from the raw error widths and weighted site separation in the Stieltjes calculation.\\
\bottomrule
\end{tabularx}

\section{Formal proof map}\label{sec:supp-formal}
The names are source declarations in the accompanying Lean~4 project. Where a result combines several declarations, check their hypotheses at the interfaces. The article includes analytic arguments for the complete moving switching curve, the passage to continuous sampling designs, the chi-square confidence calibration and the full Poisson likelihood calculation.
\begin{description}\raggedright
\item[Theorem~\articleref{n-thm:main}.] \path{PhysicalCollision.exponentialDistance} specifies the physical assertion. \path{ClusterTheoremOne.exponentialDistance} proves it, and \path{ClusterPhysicalSites.finiteWitness} supplies the physical construction. The remainder is uniform over distinct reference sites, positive normalized weights and a compact range of \(\lambda\) inside \((0,1)\). The grid, covariance and interior centre are fixed.
\item[Corollary~\articleref{n-cor:one}.] \path{EndpointFace.face_count} and \path{EndpointWhitening.absolute}. The first covers the contact count and the second the one-surplus-channel formula. The fast endpoint can generate a limiting direction.
\item[Theorem~\articleref{n-thm:inflation}.] \path{ClusterSchurOrthogonal.inverse_principal}, \path{ConeBudget.sharp_closed_cone}, \path{GaussianBudgetPhysical.exact} and \path{ReplicationAsymptotics.inflation}. The Gaussian calculation uses the known reference and covariance of one full-vector draw. The inflation concerns the unrounded leading budget.
\item[Theorem~\articleref{n-thm:aperture}.] \path{EndpointRaw.raw_tp}, \path{EndpointAperture.outward} and \path{EndpointBoundary.raw_minimal_cosine}. The design geometric comparison uses positive diagonal weights. The design supremum is handled by \path{EndpointWorstDesign.all_designs} and \path{EndpointWorstDesign.finite_strict}.
\item[Theorem~\articleref{n-thm:fixed}.] \path{SingularFixed.raw_fixed}, \path{SingularBudget.sharp_inflation}, \path{SingularRates.raw_joint} and \path{SingularRecovery.witness_ok}. The shared diagonal is fixed. The joint limit permits either sign of displacement at a fixed query fraction. \path{RoundFiveAlignment.witness_in_plane}, \path{RoundFiveAlignment.limiting_raw} and \path{RoundFiveAlignment.limiting_dual_alignment} identify the plane and limiting vector in the shorter proof.
\item[Theorem~\articleref{n-thm:witness}.] \path{KernelDistance.chart}, \path{ClusterBanachDual.formula} and \path{ClusterKernelPlan.design}. The local chart evaluates at the physical rates \(k_*+x_i\). The data norm is fixed and the positive contrast extends to the compactified domain.
\item[Theorem~\articleref{n-thm:cauchycorner}.] \path{StieltjesDesign.time_max}, \path{StieltjesPerturbSupport.uniform_threshold} and \path{StieltjesAxis.added_point_max}. The inverse-Gram bound, the physical support test and uniqueness use separate arguments. The endpoint calculation checks the coefficient correction for a nonmonic denominator.
\end{description}

\section{Numerical evidence and input provenance}
The code supplies exact rational certificates for nested collision patterns and finite correlated cubic examples, simulated Gaussian experiments, and the Stieltjes corner calculations. The reproducibility archive supplies the generation scripts, scripts for replaying the certified cases and the Lean toolchain and dependency pins.

The fluorescence analysis uses the data of Kaye, Foster, Yoo and Needleman (2017), \href{https://doi.org/10.1371/journal.pone.0169337}{PLOS ONE 12 e0169337}. The \href{https://github.com/bryankaye1/bayesian-analysis-of-fluorescent-lifetime-data/tree/f0db816995ea2aede852547dee251d82be36492e/low_photon}{pinned upstream tree} supplies two MATLAB inputs. The analysis script records and checks their SHA-256 hashes before processing. Regeneration reads those inputs from a user-selected cache or downloads them from that revision. The software distribution uses source links for the upstream inputs. The empirical analysis conditions on a single acquisition or models independent photons, depending on the row of the article's fluorescence table. The simulated Gaussian repetitions supply the operating-characteristic comparison for the specified Gaussian model.

\paragraph{Nested-collision certificates.}
To test whether very small gaps or reference weights spoil the approximation, use survival coordinates $X=e^{-k}$ and take times $1,\ldots,2r$, centre $1/2$, raw variances $1,\ldots,2r$, and limit other physical sites to $[1/4,3/4]$ in the upper construction. For $r=3$, the offsets are $(-h,h^2,h^2+h^3)$ with weights $(h^3,h,1-h-h^3)$. The two queries are at exterior offset $2h$ and within $h^5$ of the last site. For $r=2$ the offsets are $(-h,h^2)$ and the weights $(h^2,1-h^2)$. For $r=1$ the reference is the centre. We tested each order with three values of $h$, three prescribed mass fractions and two query placements.

The lower certificate evaluates the polynomial $Q^2$ over the entire axis in rational arithmetic and uses the identity $\lambda\omega Q(z)^2-L_0Q^2=\delta$. For the upper bound, fix the entire raw moment residual on the limiting covariance-normal direction and subtract the compulsory atom. To certify a rational displacement on that ray, check that two matrices are positive definite: the Hankel moment matrix and the matrix weighted by $(X-1/4)(3/4-X)$. These ensure representability on the specified interval: every univariate nonnegative polynomial of degree $\le2r$ on an interval has a sum-of-squares representation with these two weights (the Markov--Luk\'acs theorem). Positivity and separation from the convex hull of the moment curve then imply the existence of a representing measure. Thus the upper and lower computations certify bounds on the original continuous-axis infimum. The survival variable is an analytic local coordinate; in this check both the interpolation scale and the leading normal are computed in that coordinate. Under a smooth monotone change of variable with nonzero derivative, every gap quotient is its limiting derivative times $1+O(H)$ uniformly by the mean value theorem. Taking products gives the corresponding change in $P$ while each cardinal factor changes by $1+O(H)$. Thus the normalized prediction agrees to the stated order even for the smallest gaps.

\section{Correlated-noise instrument validation}
In the article, combining \articleeq{n-eq:shear-coefficient} with \articleeq{n-eq:replication-budget} gives a local budget equal to one fifth of the global leading budget. At size \(0.05\) and nominal power \(0.80\), the Gaussian threshold gives limiting worst-case power \(\Phi((\Phi^{-1}(0.95)+\Phi^{-1}(0.80))/\sqrt{5}-\Phi^{-1}(0.95))\), approximately \(0.297\).
Five separately probed toluene curves from the \href{https://github.com/ARTS-Laboratory/Dataset-time-domain-NMR-hydrocarbon-and-fuel-relaxometry/tree/b42b70089bf97f75e3062b1487f77cd35e85f800/v2}{pinned TD--NMR validation data} illustrate cross-time dependence. At the available times nearest \(0.5\), \(1\) and \(1.5\) seconds, the sample Pearson correlations are \(0.698\), \(0.621\) and \(0.977\) for the three channel pairs. This is a descriptive calculation on five processed traces from one material. A power study additionally needs calibrated mean and covariance models and matched reference and alternative preparations.
Direct waveform recording can capture a complete fluorescence decay per laser pulse \href{https://doi.org/10.1063/1.3480647}{(Muretta et al., 2010)}. A validation design starts with one data vector per independent acquisition. Select acquisition duration, gates, normalization and an independent unit such as a new randomized preparation or separately triggered measurement run. Use a calibrated reference and predeclare the queried rate and lower mass. Acquiring multiple gates from one run permits within-vector dependence. Confirm that the forward model predicts the calibrated population means after the instrument response and preprocessing.

Use dedicated reference and alternative calibration runs to estimate the mean and covariance, and compare covariance estimates across the standards. Include a separate check for between-run drift, common-mode fluctuations, detector background and a shared normalization reference. Estimate the baseline covariance from a stated convention, for example the diagonal of the calibration covariance. Before using the worst-case result, bound the condition number of the relative covariance in that convention. Report how instability in the smallest eigenvalue affects the bound. If reference uncertainty contributes materially, use a two-sample design and account for its covariance in the comparison.

Use the finite-distance contrast and sample budget at the calibrated displacement. Freeze choices before the held-out experiment. Repeat the entire budgeted experiment under the reference and a feasible near-extremal positive alternative, report size and power with binomial uncertainty, and keep the correlation estimate independent of these held-out trials. A demonstration limited to repeated gates or subsamples of a single master acquisition instead addresses the sampling and window-inference question for that acquisition.
\section{Finite-displacement certificates}
\subsection{Three consecutive readings at finite displacements}\label{sec:cubicfinite}
Three consecutive readings permit an exact calculation before taking a collision limit. The first step is to replace the three mean differences by centred moments. Write $x_*=e^{-k_*}$, $L=-x_*$ and $U=1-x_*$. A physical rate has survival displacement $y=e^{-k}-x_*\in(L,U]$, and the query has displacement $h=e^{-q}-x_*\ne0$. The added endpoint $L$ corresponds to an infinite rate. Write $T(y)=(y,y^2,y^3)$. The covariance in the centred coordinates is $S=C\Sigma C^\top$, where
\[
 C=\begin{pmatrix}1&0&0\\-2x_*&1&0\\3x_*^2&-3x_*&1\end{pmatrix}.
\]
This change of variables uses the grid $(1,2,3)$. Rescaling time gives the same calculation for $(t,2t,3t)$. Put $W=S^{-1}$ and, within this appendix, write $D=S_{22},E=S_{23},F=S_{33}$ for the entries of the two-contrast covariance.
We begin with the leading separation, which identifies the possible endpoint contacts. Minimizing over the first moment leaves the precision $G=\left(\begin{smallmatrix}F&-E\\-E&D\end{smallmatrix}\right)/(DF-E^2)$. The projected change from a single rate lies along $(1,y)$, and the surviving local derivative points along $(1,0)$. In survival units this gives
\begin{equation}\label{eq:cubic-leading}
 \gamma^2=\begin{cases}
 F/(DF-E^2),& F-E L\ge0,\ F-E U\ge0,\\
 l^2/(F-2E l+D l^2), & F-E l<0,\quad l\in\{L,U\}.
 \end{cases}
\end{equation}
The two endpoint directions bound a wedge. At most one has negative $G$-pairing with $(1,0)$. In that case the projection of $-(1,0)$, a point outside the wedge, lies on the corresponding boundary ray. Minimizing there gives the second expression. Dividing the local value $F/(DF-E^2)$ by $\gamma^2$ gives the limiting replication inflation. At $x_*=1/2$ this ratio recovers the main-text wedge formula \articleeq{n-eq:wedge-inflation}.

\paragraph{An exact minimization at finite displacement.}
Fix $h\in(L,U]\setminus\{0\}$ and $0<\lambda<1$. The optimal law on the closed interval needs the query and at most two further sites. If it needs both, one is an endpoint $l$. For $l\in\{L,U\}$ and the other site $s\in[L,U]$, define
\begin{equation}\label{eq:cubic-clipped-weight}
 R(s)=\lambda T(h)+(1-\lambda)T(s),\qquad d_l(s)=T(l)-T(s),\qquad
 p_l(s)=\left[-\frac{R(s)^\top Wd_l(s)}{d_l(s)^\top Wd_l(s)}\right]_{[0,\,1-\lambda]} .
\end{equation}
Here the brackets clip a real number to the indicated range of feasible endpoint masses. At $s=l$ put $p_l=0$. Substituting \eqref{eq:cubic-clipped-weight} gives the exact squared separation
\begin{equation}\label{eq:cubic-finite-minimum}
 \min_{l\in\{L,U\},\ s\in[L,U]}\big\|R(s)+p_l(s)d_l(s)\big\|_W^2 .
\end{equation}
To see why these candidates exhaust the alternatives, compactify the rate interval and remove exactly the compulsory query mass. Every feasible law has second centred moment at least $\lambda h^2$, so the nearest mean has positive distance from zero. Its normal defines a nonconstant cubic potential. The residual law must be supported where this cubic takes its global minimum. Subtract the minimum value. Each interior minimum is now a zero of multiplicity at least two. A cubic can therefore have at most two distinct minimum sites, and if there are two at least one is an endpoint. For given sites the optimal endpoint mass is \eqref{eq:cubic-clipped-weight}, proving \eqref{eq:cubic-finite-minimum}. The cost is continuous even as $s$ approaches $l$, since $d_l(s)\to0$ and $p_l$ is bounded.

Whitening makes the closest mean a unique Euclidean projection. Once that mean is fixed its normal fixes the minimum set. On a set of at most two sites, the total residual mass and the first moment determine the residual weights uniquely. This proves uniqueness of the compact optimizer. The physical finite-rate problem attains the same minimum exactly when this optimizer assigns zero mass to $L$. A positive atom at $L$ can be approximated by arbitrarily large finite rates.

For rational centred data, the minimization reduces to real-root isolation. On the branch with an interior endpoint mass, the squared norm is rational with numerator degree at most $12$ and denominator degree at most $6$. Its derivative numerator has degree at most $17$. The two branches with saturated mass are polynomials of degree at most six. Within each branch test the real stationary points, the clipping boundaries (degrees at most six), $s=l$ and both endpoints. A branch with identically zero derivative contributes one constant value. This procedure also covers parameters on the transition surfaces. At positive $h$, the minimizer and its positive weights identify the actual contacts.

\paragraph{Stability of the contacts.}
Fix $\lambda$. In the strict local branch of \eqref{eq:cubic-leading}, solve $R(s)^\top WT'(s)=0$ near zero. At $h=s=0$ the derivative in $s$ is $(1-\lambda)\|T'(0)\|_W^2>0$, which gives $s=-\lambda h/(1-\lambda)+O(h^2)$. The cubic potential minus its minimum candidate factors as $(y-s)^2(q_2+q_3y)$. After division by $\lambda h^2/(1-\lambda)$ the affine factor tends uniformly to $(F-Ey)/(DF-E^2)$ by elimination of the first moment. For small $h$ it stays positive at both endpoints and hence throughout the interval.

In the strict active regime solve the normal equations for $s,p$ along $T'(s)$ and $T(l)-T(s)$. At zero the Jacobian is the Gram matrix of $T'(0),T(l)$ with its first column multiplied by $1-\lambda$, and is nonsingular. The coefficient of $p$ at order $\lambda h^2/(1-\lambda)$ is the strictly positive projection length along the ray $(1,l)$ divided by $l^2$, the endpoint displacement factor. The cubic has a double root at $s$ and a root at $l$. Its normalized limit is $y^2$ times the positive supporting affine factor, which has a unique simple endpoint zero at $l$. The factored cubic consequently remains nonnegative on $[L,U]$ for small $h$. Thus both classifications persist for sufficiently small nonzero displacements against all probability laws.

\paragraph{Splitting of the finite thresholds.}
A finite displacement shifts the value of the shear at which an endpoint acquires mass. Take $x_*=1/2$ and the whitened curve $T_c=(y,y^2-cy^3,y^3)$. Write $\beta=\lambda/(1-\lambda)$. Near $c=1/l$, where $l=\pm1/2$, the finite-displacement activation threshold is analytic through $h=0$ and satisfies
\begin{equation}\label{eq:cubic-switch}
 c_l(h)=l^{-1}+(1+7\beta)h+O(h^2).
\end{equation}
The endpoint $l$ is active precisely on the side $l(c-c_l(h))>0$ for all sufficiently small nonzero $h$. At $c=1/l$ the endpoint weight is zero on the side $lh>0$. On the other side $lh<0$ its mass is
\begin{equation}\label{eq:cubic-critical-mass}
 p=-\beta(1+7\beta)h^3/l^3+O(h^4).
\end{equation}
At the limiting threshold the endpoint mass therefore first appears at cubic order. The leading separation is of order $h^2$.

First locate the change of sign in the potential of the two-site law. Let $s_0$ be its analytic stationary companion near zero, and put $m_j=\lambda h^j+(1-\lambda)s_0^j$. The whitened residual is $(m_1,m_2-cm_3,m_3)$. Its raw potential has quadratic and cubic coefficients $b_2=m_2-cm_3$ and $b_3=m_3-cb_2$. Stationarity gives $m_1=-(2s_0-3cs_0^2)b_2-3s_0^2m_3$, whence $s_0=-\beta h+O(h^3)$, $m_2=\beta h^2+O(h^4)$ and $m_3=\beta(1-\beta)h^3+O(h^5)$. For small nonzero $h$, $b_2>0$ and
\begin{equation}\label{eq:cubic-slope}
 b_3/b_2=-c+(1-\beta)h+O(h^2).
\end{equation}
The difference between the potential at $y$ and at $s_0$ is $b_2(y-s_0)^2[1+(b_3/b_2)(y+2s_0)]$. At $l$, after cancelling $h^2$, the bracket extends analytically. Its expansion begins $1-cl+[2\beta c+l(1-\beta)]h$, with derivative $-l$ in $c$ at the base point. Substituting \eqref{eq:cubic-slope} in the bracket and applying the implicit function theorem gives \eqref{eq:cubic-switch} and its sign test. The bracket stays positive at the opposite endpoint.

To identify the optimizer when the bracket becomes negative, observe that a competitor of norm $O(h^2)$ exists uniformly here. Every minimizing law therefore has second centred moment $O(h^2)$ and must place some residual mass near zero. A local singleton would satisfy the stationary equation defining $s_0$, whose potential has just lost its global minimum there. A second site at the opposite endpoint $l'=-l$ would require a negative weight: the two normal equations, solved by the implicit function theorem, give $p/h^2$ with leading sign $-\operatorname{sign}(1-c l')<0$ near $c=1/l$. This sign follows by projecting the residual $(0,\beta,0)$ onto the endpoint ray after eliminating the first coordinate. Thus the second site lies at $l$. When the bracket vanishes at $l$, the singleton remains feasible and optimal, and uniqueness still applies.

It remains to verify the size of the new atom by a global certificate at $c=1/l$. Write
$s=hv$ with $v=-\beta+h^2x$ and write the endpoint mass as $h^3P$.
Let $M_j=\lambda+(1-\lambda)v^j$ for $j=2,3$, and put
\[
 \begin{aligned}
 N&=-2v(M_2-hM_3/l)/l+(l+2s)M_3,\\
 D&=-2v\{h(l^2-s^2)-h(l^3-s^3)/l\}/l+(l+2s)(l^3-s^3).
 \end{aligned}
\]
Equality of the potential at $l$ and $s$ gives $P=-N/D$. At $h=0$ the denominator is $l^4$ and $P=P_0=-\beta(1+7\beta)/l^3$. The stationarity equation at $s$, divided by $h^3$, reduces at zero to $(1-\lambda)x+P_0l-2\beta^2=0$. Choose a closed interval containing the root in its interior. For sufficiently small $h$, continuity preserves the signs at its ends, so a root exists in the interval. Bounded first derivatives of $D$ and $N+P_0D$ on this compact strip give $|P-P_0|\le C|h|$ uniformly in $x$.

At the root the potential difference is exactly $(y-s)^2 b_3(y-l)$ with $l b_3/h^2\to-\beta$. This polynomial is nonnegative on the entire closed interval and vanishes at both companion sites. For $lh<0$ all three weights are positive. Integrating the polynomial against any admissible law proves global optimality and gives the fourth-order error in \eqref{eq:cubic-critical-mass}. At $l=-1/2$, finite rates approaching infinity realize the physical infimum in the limit. At $l=1/2$ all three sites are finite and the physical law attains the optimum.

\section{Further instrument and design calculations}
\paragraph{Least conditioning needed to impose a remote correction.}
Suppose instead that an experimenter specifies the desired correction $t\in T_0$. Which covariance realizes it with the least distortion? The residual is $R=v_0+t$. Write $F=T_0^*\cap t^\perp$ for the admissible normal directions and $p=P_F R$ for the Euclidean projection onto this face. If $p=0$, every positive definite metric fails the optimality condition for $t$. For $p\ne0$ put $s=\sqrt{1-\|p\|^2/\|R\|^2}$. The smallest condition number is
\[
 K_{\min}(t)=(1+s)/(1-s).
\]
The projection condition for $t$ is $GR\in F$. If $p=0$, every vector in $F$ has nonpositive pairing with $R$, whereas $R^\top GR>0$. For $p\ne0$ the projection inequality gives the largest cosine between $R$ and a unit vector in $F$ as $\|p\|/\|R\|$. To bound the turn produced by $G$, let $m,M'$ be its extreme eigenvalues and set $\alpha=2/(m+M')$. The inequality $\|R-\alpha GR\|\le e_K\|R\|$ bounds the sine of the angle by $e_K$. For attainment, let $c=\|p\|/\|R\|$. In the plane of $R,p$ take the first axis along $R$ and the second toward $p$, and set
\[
 G=\begin{pmatrix}c^2&cs\\ cs&1+s^2\end{pmatrix}.
\]
This matrix sends $R$ in the direction of $p$ and has eigenvalues $1\pm s$. Extend it by the identity outside the plane. For parallel directions take $I$. Positive definiteness makes the total minimizing correction unique. The contact independence proved in Section~\articleref{n-sec:remotecontacts} also determines the remote amplitudes. For a fixed target direction the optimal condition ratio follows from the extreme eigenvalues in Wolkowicz's Theorem~5.1 and equation~(5.3) \cite{wolkowicz}. Here the normal ranges over an entire dual face. Projecting $R$ onto that face selects the direction that requires the least distortion.

\paragraph{Correlation patterns on the three-reading grid.} The sign condition in \articleeq{n-eq:wedge-inflation} also distinguishes two common correlation models. With unit variances and AR(1) correlation $\rho^{|i-j|}$ on the three sampling times, the tests $16(S_2\pm V_2/2)$ give $43-58\rho+16\rho^2$ and $79-110\rho+32\rho^2$. Both are positive for $-1<\rho<1$. For equal off-diagonal correlations the corresponding values are $43-42\rho$ and $79-78\rho$, again positive over the admissible range. Thus these models retain the local leading constant even at high correlation. The singular family in Theorem~\articleref{n-thm:fixed} has a different pattern of correlations. In dimension $n$, standardized off-diagonal correlations bounded in absolute value by $a<1/(n-1)$ give a condition cap $[1+(n-1)a]/[1-(n-1)a]$ by Gershgorin's theorem; Theorem~\articleref{n-thm:inflation} then bounds the cost.

\paragraph{Calibration uncertainty and design.}
Suppose a calibration gives $(1-\epsilon)\Sigma\preceq\widehat\Sigma\preceq(1+\epsilon)\Sigma$ for $0\le\epsilon<1$. Here $\epsilon$ measures calibration uncertainty. Comparing norms before taking the infimum bounds the estimated-to-true ratio of each finite distance and each sharp constant between $(1+\epsilon)^{-1/2}$ and $(1-\epsilon)^{-1/2}$ whenever the ratio is defined. The leading sample-budget ratio lies in $[1-\epsilon,1+\epsilon]$ and the corresponding inflation ratio in $[(1-\epsilon)/(1+\epsilon),(1+\epsilon)/(1-\epsilon)]$. The unique total correction varies continuously as positive definite metrics converge to a positive definite limit: coercivity bounds the minimizers and uniqueness of projection identifies their limit. Its support can change at a threshold.

If the same relative calibration bound holds for every design on a menu, maximizing the estimated global constant achieves at least $\sqrt{(1-\epsilon)/(1+\epsilon)}$ times the true optimal constant. This guarantee is deterministic. Applying it to an estimated covariance with a stated confidence level requires a sampling bound for the calibration experiment.

For example, additive common-mode noise has quotient covariance $I+\tau uu^\top$, with projected loading $u$ in reference coordinates. Its precision is $G=I-\tau uu^\top/(1+\tau\|u\|^2)$. At a generator $s$, the sign test reads $v_0^\top s+\tau[\|u\|^2 v_0^\top s-(u^\top v_0)(u^\top s)]\ge0$. The infimum of the positive crossing times gives the breakdown threshold, with value infinity if all signs stay nonnegative.

A condition-number cap controls relative distortion. Absolute separation also requires the noise scale or an experimental cost convention. On a finite menu with a separate scale constraint and a common cap, maximizing $c_*$ minimizes the worst relative inflation. The reference and covariance are known in the stated Gaussian experiment. If a comparison instead uses an independent control mean to remove a shared offset, its covariance adds to the sample-mean covariance.

\paragraph{Which Chebyshev assumptions are needed?}
On a compact interval an extended Chebyshev (ET) space of dimension $m+1$ has at most $m$ zeros counted with multiplicity for every nonzero member. An ordered extended complete Chebyshev (ECT) system has this property for each initial segment. A full-rank $M$-channel subsystem with the constant and the ET property supplies $h$ by prescribing an $M$-fold zero and using the zero count. Alternatively, one can check the two hypotheses of Theorem~\articleref{n-thm:witness} directly. Endpoint zeros on a compactification must contribute to the zero count, or the required endpoint positivity must be checked directly. If the full space has the multiplicity count on $K$, the optimizing certificate has $2i+e\le n-M$ at remote interior and endpoint contacts; this count is additional to the general finite representation. 

To prescribe the locations as well as the number of contacts, let $i,e$ count chosen interior sites and endpoints, with $2i+e\le n-M$. Suppose the constant and $M+2i+e$ channels form an ET space including endpoint zeros, and that the analogous $M+i+e-1$ channel interpolation problem is nonsingular. Prescribing a zero of order $M$, the chosen double zeros and endpoint zeros gives a nonnegative potential with precisely these contacts. The second interpolation condition gives linear independence of the lower jets and remote differences. The covariance construction \articleeq{n-eq:contact-precision} therefore realizes any prescribed positive coefficients at these contacts, uniquely.

\paragraph{Independent channels.} Which instruments give the same answer from local derivatives as from the full rate interval, for every choice of independent channel variances? Write $B$ for the raw $n$ by $M$ jet matrix. Local and global coefficients agree for \emph{every} positive diagonal precision matrix if and only if for every $M$-row subset $J$ with $\det B_J\ne0$, the potential with coefficients $B_J^{-\top}e_M$ on $J$ is globally nonnegative after subtracting its centre value. Indeed the full minimum-variance interpolator is a convex combination of precisely those subgrid interpolators with weights proportional to $(\det B_J)^2\prod_{i\in J}W_{ii}$ by \articleeq{n-eq:subgrid-contrast}. Conversely, concentrate positive diagonal weights on any chosen nonsingular $J$ by sending the others to zero. The interpolator converges to its subgrid version because the limiting Gram matrix stays positive definite. A strictly negative value would persist for a positive diagonal precision.

The choice of channel coordinates matters even for independent errors. On $[-1/2,1/2]$ set $f(y)=(y,y^2,y^2+6y^3)$ and use independent unit errors and centre zero. The initial segments with the constant span all successive polynomial spaces. Projecting out the first derivative leaves top jet $(1,1)$ and remote directions $(1,1+6y)$ up to positive scale. The endpoint $y=-1/2$ has direction $(1,-2)$. Its optimal positive coefficient is $1/5$. The residual $(6/5,3/5)$ pairs nonnegatively with every direction since $1+6y\ge-2$. The squared distance is consequently $9/5$, compared with the local value $2$. The experiment requires $10/9$ times the leading replication budget predicted from the local derivatives, even though all three errors are independent with unit variance.

\paragraph{Two ways local information can be lost.}
On $[-1,1]$, $(1,k^3,k^6)$ is an ordinary Chebyshev system by the strictly increasing coordinate $u=k^3$. With centre zero, Euclidean data norm and required mass $\lambda$ at $h$, Theorem~\articleref{n-thm:witness} in the regular $u$ coordinate has $\omega=1,\ d^2=h^6,\ \gamma=1$. Thus $D=\beta h^6(1+O(|h|^3))$. Directly, placing the remaining mass at $u=-\beta h^3$ gives the upper bound $\beta h^6$. Integrating $(u+\beta h^3)^2$ supplies the lower bound $\beta h^6/\sqrt{1+4\beta^2 h^6}$. These explicit bounds identify the sixth power in the physical coordinate $k$ and bound the absolute error by a constant times $|h|^{12}$ for fixed $\lambda$. 

For regular coordinates with nonzero derivative, ratios of all individual gaps transform by a common derivative times $1+O(H)$ under a $C^2$ map; products and cardinal factors retain relative control under arbitrary nested gaps.

A second example shows why the global witness matters even when the derivatives at the centre are independent. Use $f(y)=(y,y^2(1-y^2))$ on $[-2,2]$ and reference $\delta_0$. For $0<h<1$, place mass $1/4$ at each of $\pm h$, mass $h^2(1-h^2)/48$ at each of $\pm2$, and the remainder at zero. Its first reading vanishes by symmetry and its second reading is exactly zero. The separation for querying $h$ with mass $1/4$ is therefore zero. Here the local two-jet has full rank while the quadratic channel changes sign away from the centre.\par
\paragraph{Cauchy response and independent measurement design.}
A rational response illustrates how to check all these conditions from the measured channels. For positive, distinct $t_i$ set $f_i(k)=1/(1+t_i k)$, $k\in[0,\infty]$. For any $m$ times the constant and readings span the rational functions $p/D_J$, $\deg p\le m$, $D_J(k)=\prod_{j\in J}(1+t_j k)$. Evaluating residues at the distinct negative poles gives independence. Finite real zeros have polynomial multiplicities; a zero at infinity lowers the numerator degree. The witness $(k-k_*)^{M}/D_J(k)$ is strictly positive off $k_*$, including infinity. The jet rows have entries $f_i(k_*)(-s_i)^j$ with $s_i=t_i/(1+t_i k_*)$. This proves the required rank, the independent-channel property on every grid, and the contact count and inverse metric construction using subspaces of every required size.\label{sec:contact-general}
More explicitly, each square confluent evaluation determinant for this rational space equals a fixed basis determinant times the confluent polynomial Vandermonde divided by the product of the positive $D_J$'s at its nodes, each to the node multiplicity. Row differentiation of division by $D_J$ produces triangular blocks with that same diagonal. The reciprocal coordinate supplies the continuous endpoint limit. Thus the oriented-minor endpoint criterion for diagonal reference metrics applies also to this genuinely rational response.

For one reference rate, suppose that readings are independent, cost the same and have common standard deviation $\sigma$. Then the two optimal times on $(0,\infty)$ have $k_*t=2\pm\sqrt3$ and receive equal allocation. To find these times, set $x=k_*s$. The squared least-squares residual for the second Taylor term becomes $(\sigma k_*^2)^{-2}\min_b\sum p_j[x_j(1-x_j)(x_j-b)]^2$. Reflection about $1/2$ makes $b=1/2$ a minimizer of the weighted supremum norm by convexity and symmetry. Its opposite extrema at $(3\pm\sqrt3)/6$ attain equal magnitude $\sqrt3/36$. Equal allocation at them makes $1/2$ the least-squares coefficient, so realizes the supremum-norm upper bound. Hence $\max\gamma=\sqrt3/(36\sigma k_*^2)$. The factorial is already included in $B_2$ for the rational kernel. This is a specialization of weighted polynomial design.

\paragraph{Using the matrix at a given tolerance.} Equation \articleeq{n-eq:stieltjes-order} holds at every $\eta>0$ and all spacings. At any specified finite tolerance the same exact corner and uniqueness follow whenever $G_*$ is positive definite and the polynomial with monomial coefficients $G_*^{-1}v_z$ has degree $r$ and all its roots in $(0,\infty)$. Positive definiteness and the orthogonality argument imply simple real roots; evaluation at $z$ is positive. For $\eta>0$ the $r$ positive reference sites and at least one distinct negative pole give $G_*\succ0$ automatically. Write $m_z=1/(v_z^\top G_*^{-1}v_z)$, $L_{\rm res}(p)=L_*(p)-m_zp(z)$ and $H_1=(L_{\rm res}(X^{i+j+1}))_{0\le i,j<r}$. When the reproducing polynomial has degree $r$, its $r$ real simple companion sites $y_i$ have positive tilted weights $q_i$ by the quadrature argument in the proof of Theorem~\articleref{n-thm:cauchycorner}. With $V_{ji}=y_i^j$, $0\le j<r$, this gives
\begin{equation}\label{eq:residual-support}
 H_1=V\operatorname{diag}(q_i y_i)V^\top,\qquad
 H_1\succ0\ \Longleftrightarrow\ y_i>0\ \text{for every }i .
\end{equation}
Since $V$ is invertible, \eqref{eq:residual-support} also identifies $H_1\succeq0$ with nonnegative companion sites. This gives a finite test using determinants without root isolation, independently of how small $\epsilon$ is. For a closed physical interval $[A,B]$ containing $z$, set $H_0=(L_{\rm res}(X^{i+j}))_{0\le i,j<r}$. The same Vandermonde congruence gives $AH_0\preceq H_1\preceq BH_0$ exactly when every companion belongs to $[A,B]$. A positive margin for all reference and query sites gives this condition in the uniform small-spacing regime.

\paragraph{What transfers to other measurement kernels?}
For continuous measurements on compact $K$, a closed target, and a feasible compact convex set of readings, the supremum is attained, equals the support-function dual infimum, and has an optimizer on at most $n+1$ sites. Section~\articleref{n-sec:statistics} derives the dual by separating the hypograph of the largest attainable mass from a point above it. For the site count take an extreme optimizer on a slice of fixed mean: a law charging $n+2$ disjoint sets of positive mass admits a signed perturbation preserving total mass and every reading by linear dependence. The compact maximum face has an extreme point, yielding the assertion.

Boundary readings distinguish primal attainment from dual attainment, and a compactified optimizer may place mass at an added endpoint. For instance on $[-1,1]$ take $f(x)=(x,(x_+)^2)$, exact mean $(0,0)$ and target $\{-1\}$. Only $\delta_0$ is feasible. A zero-cost majorant would have zero constant, and evaluating it near zero from the two sides forces its linear coefficient to vanish. It then fails at $-1$. Thus the zero dual infimum is unattained. A compactly added endpoint can also be selected uniquely by exact boundary readings, with no feasible physical law.

A two-channel example shows how the choice of data coordinates enters a moment matrix. For $f(x)=(x,x^2+x)$, $x\in[0,1]$, exact readings of $\delta_{1/2}$ are $(1/2,3/4)$. The true maximum at $1/4$ is zero by zero variance after subtracting the first reading from the second. Using the raw readings as consecutive power moments gives the erroneous value $8/9$. An invertible coordinate change of the data sends a box to a parallelepiped and can change the corner signs. With $f=(x,x^2-3x)$ a certificate $(x-y)^2$ instead has positive coefficients on \emph{both} raw coordinates when $0<y<1$. The signed correction in Theorem~\articleref{n-thm:cauchycorner} uses positive denominators and the residues of its own channels. General ET spacing corrections would require further structure.

\section{Other acquisition models and scalar allocations}
\paragraph{Independent photon counts.}
The same local distance also controls a different statistical quantity for count data. Let channel $i$ have a known positive exposure $e_i$ per repetition and a Poisson count with mean $e_i m_i$, where $m_i=m_i(\mu)$. Assume the channels are independent. Let $\mathcal D(m_0,m)$ be the Kullback--Leibler divergence of one repetition from the null to the alternative. The smallest divergence satisfies
\begin{equation}\label{eq:poisson-separation}
 \inf_{m\in C_a}\sqrt{2\mathcal D(m_0,m)}
       =\delta\,[\gamma_{\Sigma_*}+O(H)],\qquad
 \Sigma_*=\operatorname{diag}(f_i(k_*)/e_i).
\end{equation}
Indeed $m_0=f(k_*)+O(H)$ lies uniformly inside the positive orthant. The Gaussian upper construction is $O(\delta)$ away, hence has divergence $O(\delta^2)$. For any competitive mean the scalar Poisson divergences force $m-m_0=O(\delta)$: on $0<m_i\le1$ the second derivative in $m_i$ is $e_i m_{0,i}/m_i^2$, uniformly bounded below, and zero means incur infinite divergence. The quadratic comparison follows from a finite bound. For two positive means $a_i\le u_i,v_i\le b_i$, the contribution $K_i=e_i[u_i\log(u_i/v_i)+v_i-u_i]$ satisfies
\begin{equation}\label{eq:poisson-bracket}
 e_i (v_i-u_i)^2/b_i\;\le\;2K_i\;\le\;e_i (v_i-u_i)^2/a_i .
\end{equation}
To obtain these inequalities, differentiate the divergence along the segment $s\mapsto u_i+s(v_i-u_i)$. Its derivative is $e_i s(v_i-u_i)^2/[u_i+s(v_i-u_i)]$. Integrating gives the stated constants and equality at coincident means. On the shrinking neighbourhood in \eqref{eq:poisson-bracket}, the two weights tend to $e_i/f_i(k_*)$ with relative error $O(H+\delta)$. Theorem~\articleref{n-thm:main} therefore gives \eqref{eq:poisson-separation} at the mass $a=\lambda\omega$ of \articleeq{n-eq:collision-scale}.

The same argument applies to a nonnegative contrast $L$ with $L(m,m)=0$ whose small sublevel sets localize uniformly at $m_0$. Its first derivative in the second argument must vanish at equality, and its Hessian in that argument must be jointly Lipschitz near $(f(k_*),f(k_*))$, with positive definite limiting value. The conclusion identifies the leading separation in that contrast. The Gaussian experiment above supplies the exact error probabilities for Gaussian readings.

\subsection{Design under a scalar measurement budget}
So far one unit of effort bought a reading at every time. Suppose instead that each scalar reading costs one unit and the experimenter can choose its time. At time $t_i$ let $\sigma_i$ be the known standard deviation, and allocate a fraction $p_i$ of the readings there. For $N$ scalar measurements the independent channel averages have covariance $N^{-1}\operatorname{diag}(\sigma_i^2/p_i)$ on the active times, when the allocated counts are $Np_i$. Set $h_i=e^{-k_*t_i}t_i/\sigma_i$ and $Q_J(T)=\prod_{i\in J}(T-t_i)$. With diagonal noise the separation coefficient is given by a weighted regression on the lower powers of time,
\begin{equation}\label{eq:design-regression}
 (M!\gamma(p))^2=\min_{\deg v\le M-2}\sum_i p_i h_i^2[t_i^{M-1}-v(t_i)]^2 .
\end{equation}
A design using fewer than $M$ distinct times has zero leading information at this order. For a finite menu with at least $M$ times the largest coefficient is
\begin{equation}\label{eq:optimal-allocation}
 \max_p\gamma(p)=
 \max_{|J|=M}\left[M!\sum_{i\in J}\frac{1}{h_i|Q'_J(t_i)|}\right]^{-1}.
\end{equation}
On a maximizing subset in \eqref{eq:optimal-allocation}, allocate fractions proportional to $1/(h_i|Q'_J(t_i)|)$. By \eqref{eq:design-regression}, $M!\gamma(p)$ is at most the smallest weighted supremum norm of a monic polynomial of degree $M-1$. By linear programming duality the reciprocal of that norm is the minimum of $\sum_i|\eta_i|/h_i$ over coefficient extractors satisfying $\sum_i\eta_i t_i^j={\bf1}_{j=M-1}$ for $j=0,\ldots,M-1$. A basic optimum uses $M$ sites. Interpolation fixes its weights at $1/Q'_J(t_i)$. For any monic residual $w$ in \eqref{eq:design-regression}, $\sum_{i\in J}w(t_i)/Q'_J(t_i)=1$. Weighted Cauchy--Schwarz with the displayed allocation gives the matching lower bound. For a compact menu with continuous positive noise, take nested finite nets. A fixed nondegenerate subgrid bounds the minimizing monic polynomial's coefficients. The limiting maximizing subgrid stays separated: a collision makes $\sum_{i\in J}1/(h_i|Q'_J(t_i)|)$ diverge, whereas the fixed subgrid has finite cost.

Equation~\eqref{eq:optimal-allocation} is a classical $c$-optimal design \cite{elfving,dette}. The positivity result supplies its kinetic interpretation: the same allocation maximizes separation over every positive spectrum with the required query mass. For one reference rate ($r=1$), constant $\sigma$ and freely chosen positive times, the optimal dimensionless times $k_*t$ are $0.46306,2.86242$, with fractions $0.35944,0.64056$. To obtain them, minimize the supremum of $|e^{-s}s(s-b)|$. The stationary points satisfy $s_1+s_2=b+2$, $s_1s_2=b$. Equal and opposite extrema imply $e^u=(u+2)/(u-2)$ for $u=s_2-s_1>2$. Its unique root gives $w=(u+\sqrt{u^2-4})/2$, $s_1=1-1/w$ and $s_2=1+w$. Changing $b$ increases at least one extremal absolute value.

For example, take $k_*=\log 2$, per-reading noise $0.1$, query displacement $0.06$ and required fraction $1/2$. At size $.05$ and power $.80$, \articleeq{n-eq:finite-distance-dual} and \articleeq{n-eq:replication-budget} give nominal scalar budgets of $87\,958$ with the optimized times and $364\,342$ with equal allocation at $(1,2)$. These budgets use continuous allocation fractions. For integer allocations one recomputes the covariance using the rounded counts.